\documentclass[11pt,reqno]{amsart}
\usepackage[letterpaper,textwidth=6.18in,textheight=8.89in,headsep=16pt,footskip=30pt]{geometry}
\usepackage{amsmath,amssymb,amsthm,mathtools}
\usepackage{booktabs,microtype,tikz}
\usetikzlibrary{arrows.meta}
\definecolor{ink}{HTML}{142C42}
\definecolor{orbit}{HTML}{145590}
\definecolor{conic}{HTML}{B54529}
\definecolor{jade}{HTML}{007467}
\definecolor{slate}{HTML}{586878}
\definecolor{berry}{HTML}{893770}
\usepackage[colorlinks,linkcolor=orbit,citecolor=jade,urlcolor=orbit,
 pdftitle={A Classification of Power-Sum Invariants of Poncelet Triangles and the Golden Ratio},
 pdfauthor={Mohammad Hassan Murad}]{hyperref}
\newtheorem{theorem}{Theorem}[section]
\newtheorem{lemma}[theorem]{Lemma}
\newtheorem{proposition}[theorem]{Proposition}
\newtheorem{corollary}[theorem]{Corollary}
\theoremstyle{remark}
\newtheorem{remark}[theorem]{Remark}
\newtheorem*{historicalremark}{Remark}
\numberwithin{equation}{section}
\newcommand{\paperbreak}{\newpage}
\newcommand{\C}{\mathcal C}
\newcommand{\D}{\mathcal D}
\newcommand{\T}{\mathbb T}
\newcommand{\PP}{\mathcal P}
\newcommand{\N}{\mathcal N}
\newcommand{\HH}{\mathcal H}
\newcommand{\EE}{\mathcal E}
\newcommand{\RR}{\mathbb R}
\newcommand{\CC}{\mathbb C}
\newcommand{\cyc}{\mathrm{cyc}}
\newcommand{\re}{\operatorname{Re}}
\newcommand{\doi}[1]{\href{https://doi.org/#1}{\texttt{#1}}}
\newcommand{\arxiv}[1]{\href{https://arxiv.org/abs/#1}{arXiv:#1}}
\newcommand{\vct}[1]{\overrightarrow{#1}}
\newcommand{\panel}[1]{\par\smallskip{\small\color{ink}#1\par}}
\tikzset{geom/.style={line cap=round,line join=round,font=\footnotesize,
    text=ink,every node/.style={inner sep=2.5pt}},
    circ/.style={slate,line width=.73pt},
    caustic/.style={conic,line width=1.02pt},
    tri/.style={orbit,line width=1.02pt,fill=orbit,fill opacity=.057},
    other/.style={jade,line width=.76pt,dash pattern=on 3pt off 1.55pt},
    extra/.style={orbit!70,thin,dash pattern=on 1.6pt off 1.2pt},
    aux/.style={slate!85,thin,densely dashed}}
\newcommand{\pt}[3]{\fill[ink] (#1) circle[radius=.75pt] node[#2] {$#3$};}
\newcommand{\touchpt}[1]{\filldraw[draw=conic,fill=white,line width=.65pt] (#1) circle[radius=1.02pt];}
\newcommand{\vertices}[1]{\foreach \v in {#1}{\fill[orbit] (\v) circle[radius=.82pt];}}
\begin{document}
\title[Power-sum invariants and the golden ratio]{A Classification of Power-Sum Invariants of Poncelet Triangles and the Golden Ratio}
\author[M. H. Murad]{Mohammad Hassan Murad}
\address{Department of Mathematics, The University of Texas at Arlington, Arlington, TX, USA}
\email{mohammad.murad2@uta.edu}
\thanks{ORCID \href{https://orcid.org/0000-0002-8293-5242}{0000-0002-8293-5242}}
\begin{abstract}
For triangles inscribed in a fixed circle of radius $R$ and tangent
along their sidelines to a fixed central conic, we classify the
positive real exponents $p$ for which the sum of the $p$th powers
of the side lengths is constant. Outside the equilateral family,
only $2$, $4$ and $6$ occur. The fourth power singles out one ellipse
up to similarity. Its focal vectors from the circumcenter are
perpendicular and have length $\sqrt2\,R$. The sixth power singles
out two conics, a concentric ellipse with semiaxes $\varphi R$ and
$R/\varphi$, where $\varphi$ is the golden ratio, and a hyperbola
with one focus at the circumcenter. Each family represents, up to
rotation, every triangle of circumradius $R$ with sixth-power sum
$16R^6$. The proof uses polynomial identities in the squared side
lengths and the area to classify the even powers. Analytic continuation
of the squared chords excludes all remaining positive exponents
outside the equilateral family.
\end{abstract}

\maketitle

\section{Introduction}
How much can a triangle change shape while a power sum of its
side lengths stays fixed? For a triangle inscribed in a circle of
center $O$ and radius $R$, the classical identity
\[
 |AB|^2+|BC|^2+|CA|^2=9R^2-|OH|^2
\]
reduces the quadratic question to the motion of the orthocenter $H$.

In 1878 Weill \cite[Part~I, Theorems~I and~V]{Weill1878} studied
polygons inscribed in a circle and circumscribed about a conic with
one focus at the circle's center. He showed that the vertex centroid
is fixed and, for triangles, that the other focus is $H$. He also proved
that the sum of squared chord lengths is constant for each fixed
step \cite[Part~II, Theorems~VII--IX]{Weill1878}.

For Poncelet triangles, Dragovi\'c and Murad \cite{DM} proved that the
sum of squared side lengths is constant precisely when $O$ is the
center or a focus of the fixed central conic. What happens for other powers?
The fourth-power sum can stay fixed while $|OH|$ varies. Outside the
equilateral family, a constant sixth-power sum forces $|OH|=\sqrt5\,R$.

Let $\D$ be a nondegenerate real central conic with center $M$ and
foci $F_1,F_2$, with $F_1=F_2=M$ for a circle. A \emph{Poncelet family}
$\PP$ consists of infinitely many distinct unordered triples on
$\C=\C(O,R)$ forming nondegenerate triangles whose sidelines are
tangent to $\D$ at finite points. For $p\in\RR$ and integers $m\ge0$ put
\begin{equation}\label{eq:def}
 L_p=|AB|^p+|BC|^p+|CA|^p,\qquad I_m=L_{2m},\qquad
 \varphi=\frac{1+\sqrt5}{2}.
\end{equation}
A quantity is \emph{invariant} if it is constant on $\PP$.
We allow contact on side extensions since all three exceptional
conics for $p>2$ extend outside $\C$.

\paperbreak
\begin{theorem}[Classification of positive real powers]\label{th:main}
If $\D$ is the circle $\C(O,R/2)$, all triangles are equilateral and
$L_p=3^{1+p/2}R^p$ for every real $p$.
For any other $\D$ admitting a Poncelet family and any real $p>0$, the sum $L_p$ is
invariant if and only if one of the following holds.
\begin{enumerate}
\item[\textup{(i)}] $p=2$ and $O$ is the center or a focus of $\D$.
\item[\textup{(ii)}] $p=4$ and the vectors $\vct{OF_1},\vct{OF_2}$ are
perpendicular and both have length $\sqrt2\,R$.
\item[\textup{(iii)}] $p=6$ and $\D$ is either the ellipse centered at $O$
with semiaxes $\varphi R,R/\varphi$, or a hyperbola with a focus at $O$
and transverse and conjugate semiaxes $R/2,R$, respectively.
\end{enumerate}
In \textup{(ii)}, $L_4=27R^4$ and $L_2$ varies. In \textup{(iii)},
$L_2=4R^2$ and $L_6=16R^6$.
\end{theorem}

The \emph{equilateral family} refers to the conic $\D=\C(O,R/2)$.
A family with another conic may have an isolated equilateral member, as the
example in Section~\ref{sec:four} illustrates.

\begin{corollary}\label{cor:sim}
For a fixed outer circle, outside the equilateral family, two distinct positive
real exponents give invariant sums precisely for the pair $\{2,6\}$
and the conics in Theorem~\ref{th:main}\textup{(iii)}.
If $\D$ lies strictly inside $\C$ and the family is not equilateral,
only $p=2$ can occur.
\end{corollary}

\begin{table}[htbp]
\caption{Exceptional cases beyond the quadratic sum. The coordinates
are normalized by $O=0$, $R=1$ and chosen up to rotation.}
\label{tab:summary}
\centering
\renewcommand{\arraystretch}{1.26}
\begin{tabular*}{.96\linewidth}{@{\extracolsep{\fill}}llccc@{}}
\toprule
Conic & Foci & $L_2$ & $L_4$ & $L_6$\\ \midrule
Ellipse centered on $\C$ & $1+i,1-i$ & varies & $27$ & varies\\
Concentric ellipse & $\pm\sqrt[4]{5}$ & $4$ & varies & $16$\\
Focal hyperbola & $0,-\sqrt5$ & $4$ & varies & $16$\\
\bottomrule
\end{tabular*}
\end{table}

\subsection{Background and method}
Ogino \cite[p.~143]{Ogino} recorded a relation between the foci
of a conic inscribed in a triangle and the symmetric functions
of its vertices, citing Morley and Morley's \emph{Inversive Geometry}.
For a nested ellipse, Daepp, Gorkin and
Mortini \cite{DGM} obtained the triangles from a degree-three
Blaschke product. Symmetric functions also underlie the studies
of loci and center powers in \cite{GHR,HLGR1,HLGR2}.

This paper develops the geometry of \cite{Earlier} into a classification
of side-length power sums. In Section~\ref{sec:param} we derive the
symmetric parametrization directly from tangency, including for
hyperbolas, and distinguish the algebraic relation from the existence
of real triangles. For a derivation via the Siebeck--Marden theorem
see \cite{MuradSiebeckMarden}.

Sections~\ref{sec:tools}--\ref{sec:six} use the squared sides as roots
of a cubic determined by $L_2$ and the area. Section~\ref{sec:rotation}
recovers a concentric family from a prescribed $L_2$, up to rotations.
Sections~\ref{sec:constant} and~\ref{sec:variable} exclude the higher
even powers. When $L_2$ is fixed, we compute the degree of $L_{2m}$ in
the squared area. When $L_2$ varies, invariance would force the squared
area to be quadratic in $L_2$. An expansion at infinity rules this out
for $m\ge4$. In Section~\ref{sec:continuation} we complete the proof by
continuing the squared chords around a loop in the complex parameter
plane. This excludes $p\notin2\mathbb Z$ outside the equilateral family.

Section~\ref{sec:geometry} uses pairwise products of vertices to
realize a classical family of conics with a Cassini oval as focal
locus. Section~\ref{sec:golden} returns to the golden ratio on the
Euler line. Section~\ref{sec:questions} closes with questions about
median powers and sums of squared chords at a fixed step.

\paperbreak

% ======================================================================

\subsection*{Notation and conventions}
We write $|AB|$ for the Euclidean distance from $A$ to $B$.
Subscripts $B,C$ follow by cyclic permutation.

\begingroup
\renewcommand{\arraystretch}{1.15}
\newcommand{\notationgroup}[1]{%
  \multicolumn{2}{@{}l}{\textbf{#1}}\\
  \midrule}
\medskip
\noindent
\begin{tabular}{@{}p{.205\linewidth}@{}p{.795\linewidth}@{}}
\toprule
\notationgroup{Geometry of the triangle and the conics}
$\C=\C(O,R),\, \D$ & Circumcircle of $ABC$ and fixed central conic\\
$\PP$ & Poncelet family for $(\C,\D)$\\
$M,\; F_1,F_2$ & Center and foci of $\D$\\
$d_i$ & Distance $|OF_i|$ from the circumcenter to the $i$th focus\\
$\Pi(X)$ & Product of vertex distances $|AX|\,|BX|\,|CX|$\\
$G,\;H,\;N$ & Centroid, orthocenter and nine-point center of $ABC$\\
$\Delta=[ABC]$ & Unsigned area of $ABC$\\
$M_A,\;m_A$ & Midpoint of $BC$ and median length $m_A=|AM_A|$\\
$H_A$ & Foot of the altitude from $A$ to the line $BC$\\
$T_A$ & Intersection of the tangents to $\C$ at $B$ and $C$, when finite\\
$\N,\;\mathcal T$ & Nine-point circle of $ABC$ and circumcircle of $T_AT_BT_C$\\
\addlinespace[.7em]
\notationgroup{Power sums and symmetric functions of the squared sides}
$L_p$ & $|AB|^p+|BC|^p+|CA|^p$\\
$I_m$ & $L_{2m}$ for integers $m\geq 0$\\
$J_p$ & $m_A^p+m_B^p+m_C^p$\\
$x,\;y,\;z$ & $|BC|^2,\;|CA|^2,\;|AB|^2$, respectively\\
$S$ & $x+y+z=I_1=L_2$\\
$T$ & $xy+yz+zx$\\
$U$ & $xyz=16R^2\Delta^2$\\
\bottomrule
\end{tabular}\par

\medskip\noindent
We identify each point with its complex coordinate.
Unless otherwise indicated, we normalize the circumcircle by
taking $O=0$ and $R=1$.

\medskip\noindent
\begin{tabular}{@{}p{.205\linewidth}@{}p{.795\linewidth}@{}}
\toprule
\notationgroup{Normalized complex coordinates}
$\T$ & Unit circle $\{z\in\CC:|z|=1\}$\\
$z_1,z_2,z_3$ & Complex coordinates of $A,B,C$, respectively\\
$a_1,a_2$ & Complex coordinates of $F_1,F_2$, respectively\\
$s,\;q$ & $a_1+a_2$ and $a_1a_2$, respectively\\
$e_1,e_2,e_3$ & Elementary symmetric functions of $z_1,z_2,z_3$\\
$\lambda$ & $e_3=z_1z_2z_3$, with $|\lambda|=1$ for real triangles\\
$\ell,\; K$ & Full major or transverse axis length and $K=\ell^2-|a_1-a_2|^2$\\
$P_\lambda(Z)$ & Vertex polynomial $\prod_{j=1}^3(Z-z_j)$\\
$\sigma_k$ & Vertex power sum $\sum_{j=1}^n z_j^k$ ($n=3$ for triangles)\\
\bottomrule
\end{tabular}\par
\endgroup

\medskip\noindent
\textbf{Coefficient extraction.}
For a polynomial, power series or Laurent series
$F(t)=\sum_j c_jt^j$, the square bracket operator
$[t^k]$ extracts the coefficient of $t^k$.
Thus $[t^k]F(t)=c_k$, with $c_k=0$ if the term
is absent. For example, $[t^3]V(t)=0$ for any polynomial $V$ of degree at most two.

\paperbreak

% ======================================================================
\section{The focal parameters and the real family}\label{sec:param}
Normalize $O=0$ and $R=1$, and write $\T=\{z\in\CC:|z|=1\}$.
Let $a_1,a_2$ represent the foci, $s=a_1+a_2$, $q=a_1a_2$.
Denote by $\ell$ the full major or transverse axis length, and put
$K=\ell^2-|a_1-a_2|^2$. Thus $K$ is four times the squared minor
semiaxis for an ellipse and minus four times the squared conjugate
semiaxis for a hyperbola.

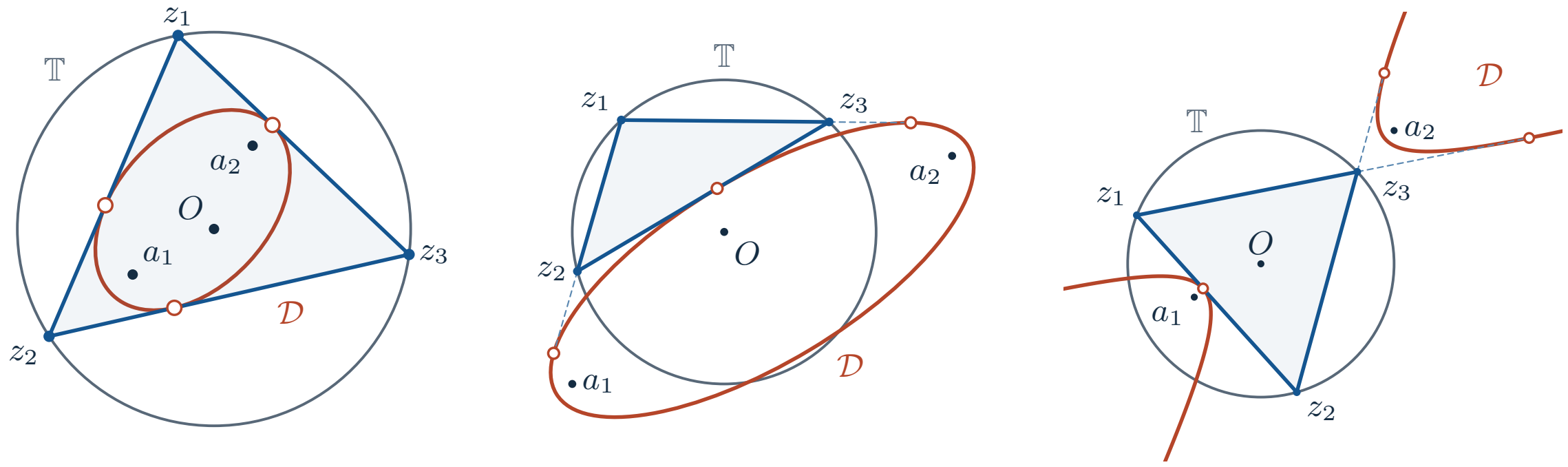
\begin{figure}[htbp]
\centering
\begin{minipage}[b]{.313\linewidth}\centering
\begin{tikzpicture}[geom,scale=1.89]
\path[use as bounding box](-1.22,-1.22)rectangle(1.22,1.22);
\draw[circ](0,0) circle(1);
\draw[caustic,rotate around={47.030914:(-.108641,.095965)}]
 (-.108641,.095965) ellipse (.593100 and .389437);
\coordinate(A) at (-.182681,.983172);
\coordinate(B) at (-.838239,-.545304);
\coordinate(C) at (.991580,-.129494);
\draw[tri](A)--(B)--(C)--cycle;
\vertices{A,B,C}
\node[above]at(A){$z_1$};\node[below left]at(B){$z_2$};
\node[right]at(C){$z_3$};
\pt{0,0}{above left}{O}
\pt{-.413545,-.231359}{above right}{a_1}
\pt{.196263,.423288}{below left}{a_2}
\touchpt{-.20163,-.40064}\touchpt{.29721,.52846}\touchpt{-.55264,.12060}
\node[slate]at(-.81,.81){$\T$};
\node[conic]at(.39,-.425){$\D$};
\end{tikzpicture}
\panel{(a) Both foci inside}
\end{minipage}\hfill
\begin{minipage}[b]{.325\linewidth}\centering
\begin{tikzpicture}[geom,scale=1.46]
\path[use as bounding box](-1.46,-1.56)rectangle(1.84,1.59);
\draw[circ](0,0) circle(1);
\draw[caustic,rotate around={30.963757:(.25,-.25)}]
(.25,-.25) ellipse(1.581139 and .612372);
\coordinate(A)at(-.677204,.735795);
\coordinate(B)at(-.965920,-.258839);
\coordinate(C)at(.690679,.723162);
\draw[extra](B)--(-1.12253,-.79837) (C)--(1.22765,.71820);
\draw[tri](A)--(B)--(C)--cycle;
\vertices{A,B,C}
\node[above left]at(A){$z_1$};\node[left]at(B){$z_2$};
\node[above right]at(C){$z_3$};
\pt{0,0}{below right}{O}\pt{-1,-1}{right}{a_1}\pt{1.5,.5}{below left}{a_2}
\touchpt{-.04640,.28624}\touchpt{1.22765,.71820}\touchpt{-1.12253,-.79837}
\node[slate] at(0,1.16){$\T$};\node[conic] at(.83,-.88){$\D$};
\end{tikzpicture}
\panel{(b) Both foci outside}
\end{minipage}\hfill
\begin{minipage}[b]{.34\linewidth}\centering
\begin{tikzpicture}[geom,scale=1.28]
\path[use as bounding box](-1.53,-1.54)rectangle(2.33,2.05);
\begin{scope}
\clip(-1.48,-1.48)rectangle(2.26,1.89);
\draw[circ](0,0) circle(1);
\begin{scope}[shift={(.25,.375)},rotate=39.805571]
\foreach \i in {-1,1}{
 \draw[caustic,samples=85,domain=-2:2,variable=\u]
 plot({\i*.88388348*cosh(\u)},{.41457810*sinh(\u)});}
\end{scope}
\end{scope}
\coordinate(A)at(-.93116,.364611);\coordinate(B)at(.269525,-.962993);
\coordinate(C)at(.723493,.690331);
\draw[extra](C)--(.92694,1.43128) (C)--(2.01413,.9444);
\draw[tri](A)--(B)--(C)--cycle;
\vertices{A,B,C}
\node[above left]at(A){$z_1$};\node[below right]at(B){$z_2$};
\node[below right,xshift=4pt]at(C){$z_3$};
\pt{0,0}{above}{O}\pt{-.5,-.25}{below left}{a_1}\pt{1,1}{right}{a_2}
\touchpt{.92694,1.43128}\touchpt{2.01413,.9444}\touchpt{-.43419,-.1849}
\node[slate] at(-.48,1.07){$\T$};\node[conic] at(1.72,1.42){$\D$};
\end{tikzpicture}
\panel{(c) One focus inside}
\end{minipage}
\caption{Three real configurations. Open dots mark the points of contact
with $\D$. Dashed segments extend the sidelines to contacts outside the
triangle. The first two conics are ellipses and the third is a hyperbola.}
\label{fig:three}
\end{figure}

\begin{proposition}[Symmetric parametrization]\label{prop:param}
Let $z_1,z_2,z_3$ be distinct points of $\T$ with elementary symmetric
functions $e_1,e_2,e_3$. Their sidelines are tangent to $\D$ precisely
when
\begin{align}
 \ell&=|1-\overline{a_1}a_2|,\qquad
 K=(1-|a_1|^2)(1-|a_2|^2),\label{eq:axis}\\
 e_1&=s+\overline q\lambda,\quad
 e_2=q+\overline s\lambda,\quad e_3=\lambda,\quad |\lambda|=1,
 \label{eq:param}
\end{align}
where for a hyperbola we exclude triples with an asymptotic sideline.
\end{proposition}
\begin{proof}
The \emph{dual conic} is the set of tangent lines to a conic, viewed
as points in the plane of line coordinates. To find its equation,
use principal axes centered at $M$ and write the conic as
$X^2/A^2+\varepsilon Y^2/B^2=1$, where $\varepsilon=1$ for an ellipse
and $-1$ for a hyperbola. The foci are $(\pm c,0)$ with
$c^2=A^2-\varepsilon B^2$, and $K=4\varepsilon B^2$.

A tangent $n_1X+n_2Y=h$ with unit normal and finite contact satisfies
\[
 h^2=A^2 n_1^2+\varepsilon B^2 n_2^2 .
\]
Indeed, at a point $(X_0,Y_0)$ the tangent has equation
\[
 \frac{X_0X}{A^2}+\varepsilon\frac{Y_0Y}{B^2}=1 .
\]
For $h\ne0$, matching coefficients after division of the line
equation by $h$ gives $(X_0,Y_0)=(A^2n_1/h,\varepsilon B^2n_2/h)$.
Substitution into the conic gives the displayed condition and proves
the converse. For $h=0$ the equation gives only
the asymptotes of a hyperbola, which we exclude. Subtracting
$c^2n_1^2$ shows that the product of the signed distances from the
foci to a tangent is $(h-cn_1)(h+cn_1)=K/4$.

\paperbreak
In complex coordinates the chord through $u,v\in\T$ has equation
$w+p\overline w=d$, where $p=uv$ and $d=u+v$. Write $p=e^{2i\theta}$.
Dividing by $2e^{i\theta}$ gives $\re(e^{-i\theta}w)=d/(2e^{i\theta})$,
a real equation with unit normal. The two signed distances are therefore
$(d-a_j-p\overline{a_j})/(2e^{i\theta})$. Their product gives the dual
equation in chord coordinates,
\begin{equation}\label{eq:dual}
 (d-a_1-p\overline{a_1})(d-a_2-p\overline{a_2})=Kp .
\end{equation}

Let $z$ be the opposite vertex. Then $d=e_1-z$, $p=z^2-e_1z+e_2$,
$d^2=e_1d-e_2+p$, $dp=e_1p-\lambda$ and $p^2=e_2p-\lambda d$.
The left side of \eqref{eq:dual} minus the right side becomes
\[
(e_1-s-\overline q\lambda)d+
(1+\overline q e_2-\overline s e_1+2\re(a_1\overline{a_2})-K)p
+q-e_2+\overline s\lambda .
\]
This polynomial in $z$ has degree at most two and vanishes at the
three vertices. Since $1,d,p$ have distinct degrees, their coefficients
vanish separately. Those of $d$ and $1$ give \eqref{eq:param}.
Substitution in the coefficient of $p$ cancels $\lambda$ and leaves
\[
 K=1+|q|^2-|s|^2+2\re(a_1\overline{a_2})
   =(1-|a_1|^2)(1-|a_2|^2).
\]
Adding $|a_1-a_2|^2$ gives $\ell^2=|1-\overline{a_1}a_2|^2$.
Conversely, \eqref{eq:axis} and \eqref{eq:param} make all three
coefficients vanish, giving \eqref{eq:dual} for each sideline.
\end{proof}

Ogino's equation~(1) \cite[p.~143]{Ogino} is the identity for $e_1$
in \eqref{eq:param}. The second follows from $e_2=\lambda\overline{e_1}$
on $\T$. See also \cite[Theorem~1]{GHR} for the nested case.

\begin{historicalremark}[Weill's angular equations]
Suppose $a_1=0$ and rotate so that $a_2=b\in\RR$. For consecutive
vertices $u=e^{i\theta_j}$ and $v=e^{i\theta_{j+1}}$, division of
\eqref{eq:dual} by $2uv$ gives
\[
 \cos(\theta_{j+1}-\theta_j)-b(\cos\theta_j+\cos\theta_{j+1})
 +1-\frac K2=0.
\]
This is Weill's equation \cite[Part~II, Theorem~XXVIII, p.~301]{Weill1878}
with $A=-b$ and $B=1-K/2$. For triangles, \eqref{eq:axis} gives
$K=1-b^2$, hence $B=(1+b^2)/2$.
\end{historicalremark}

\begin{corollary}[Generalized Chapple--Euler relation]\label{cor:chapple-euler}
If a triangle on $\C(O,R)$ has its sidelines tangent to $\D$, put
$d_j=|OF_j|$. Let $\beta$ be the minor semiaxis for an ellipse
$(\varepsilon=1)$ or the conjugate semiaxis for a hyperbola
$(\varepsilon=-1)$. Then
\[
 (R^2-d_1^2)(R^2-d_2^2)=4\varepsilon\beta^2R^2.
\]
\end{corollary}
\begin{proof}
In units of $R$, \eqref{eq:axis} gives
$(1-|a_1|^2)(1-|a_2|^2)=K=4\varepsilon\beta^2/R^2$.
Substitute $|a_j|=d_j/R$ and multiply by $R^4$.
\end{proof}
Aiyar \cite[Lemma~II]{Aiyar} credits the elliptic formula to Genese,
\emph{Educational Times}, Question~10879. For the signed relation
and its applications see Dragovi\'c and Murad \cite{DM}.

\subsection{Admissible parameters}
Assume \eqref{eq:axis}. Since $K\ne0$ and $\ell>0$, neither focus
lies on $\T$ and $\overline{a_1}a_2\ne1$. The sign of $K$ distinguishes
the two elliptic configurations in Figure~\ref{fig:three} from the
hyperbolic one. By \eqref{eq:param}, the vertices are the roots of
\begin{equation}\label{eq:cubic}
 P_\lambda(Z)=Z(Z-a_1)(Z-a_2)
        -\lambda(1-\overline{a_1}Z)(1-\overline{a_2}Z).
\end{equation}
Write $P_\lambda=N-\lambda D$ and $B=N/D$. The restrictions on
the foci make $N,D$ coprime and $D$ nonzero on $\T$.
Since $|Z-a_j|=|1-\overline{a_j}Z|$ on $\T$, the map $B$ takes $\T$
into itself. All three vertices satisfy $B(z_j)=\lambda$.

A parameter $\lambda\in\T$ is \emph{admissible} if $P_\lambda$ has
three distinct roots on $\T$ and no sideline is an asymptote.
When both foci lie inside $\T$, each factor $(Z-a_j)/(1-\overline{a_j}Z)$
winds once with strictly increasing argument. Thus $B$ winds three
times and every $\lambda\in\T$ is admissible \cite{DGM}.

\paperbreak
\begin{proposition}[Tangent chords and fibers of $B$]\label{prop:tangent-fibers}
Assume $K=(1-|a_1|^2)(1-|a_2|^2)$. For distinct $u,v\in\T$ whose
joining line is not an asymptote, this line is tangent to $\D$
if and only if $B(u)=B(v)$. A real Poncelet family exists if and
only if some tangent to $\D$ cuts $\T$ in two distinct points.
\end{proposition}
\begin{proof}
For $d=u+v$ and $p=uv$, direct expansion gives
\[
 \frac{N(u)D(v)-N(v)D(u)}{u-v}
 =(d-a_1-p\overline{a_1})(d-a_2-p\overline{a_2})-Kp .
\]
The first assertion follows from \eqref{eq:dual}.

Each sideline supplies such a tangent. Conversely, vary the point
of contact of one such tangent slightly. Nearby tangents still cut
$\T$ in distinct points $u,v$ with $B(u)=B(v)=\lambda$. Each cubic
accounts for at most three chords, so infinitely many parameters occur.
Discard the finitely many critical values of $B$ and the at most two
parameters arising from asymptotic chords. The third root is then
$w=\lambda/(uv)\in\T$ by Vieta's formula. All three roots are distinct,
and $B(u)=B(v)=B(w)$ gives the remaining tangencies.
\end{proof}

The ellipse $x^2/(5/2)^2+y^2/(3/2)^2=1$ has foci $\pm2$ and satisfies
$(1-4)^2=4(3/2)^2$. It contains $\T$ in its interior, so it has no
tangent chord. This explains the extra hypothesis over the reals.

\begin{remark}[Symmetric reduction]\label{rem:reduction}
Simple unit roots persist on a small parameter arc. Indeed, for
$\lambda\in\T$, reciprocal conjugation $Z\mapsto1/\overline Z$
permutes the roots and hence fixes each locally unique branch near
a simple unit root. On $\T$ we may replace conjugates by reciprocals.
A symmetric rational expression in the vertices and their conjugates
is therefore rational in $e_1,e_2,e_3$, hence in $\lambda$.
Each parameter specifies one unordered triple, so a rational identity
on $\PP$ holds identically. We may evaluate it even off $\T$ wherever
defined. Section~\ref{sec:continuation} treats powers with $p/2\notin\mathbb Z$.
\end{remark}

\begin{corollary}[Focal distance products]\label{cor:focal-distance-product}
For a triangle $ABC$ on $\C(O,R)$ whose sidelines are tangent to $\D$,
put $\Pi(X)=|AX|\,|BX|\,|CX|$ and $d_i=|OF_i|$. Let $\ell$ be the
full major or transverse axis length and $\beta$ the minor or conjugate
semiaxis, respectively. Then
\[
 \Pi(F_i)=\ell\,\bigl|R^2-d_i^2\bigr|\quad(i=1,2),\qquad
 \Pi(F_1)\Pi(F_2)=4R^2\beta^2\ell^2 .
\]
Thus each focal product is invariant. For an ellipse,
\[
 \sqrt{\Pi(F_1)\Pi(F_2)}=\frac{4R}{\pi}\operatorname{Area}(\D).
\]
\end{corollary}
\begin{proof}
In units of $R$, evaluate \eqref{eq:cubic} at $a_i$. Since $|\lambda|=1$,
for $\{i,j\}=\{1,2\}$ we obtain
\[
 \frac{\Pi(F_i)}{R^3}
 =|P_\lambda(a_i)|=\bigl|1-|a_i|^2\bigr|\,|1-\overline{a_j}a_i|
 =\left|1-\frac{d_i^2}{R^2}\right|\frac{\ell}{R}
\]
by \eqref{eq:axis}. Multiply the two formulas and take absolute values
in Corollary~\ref{cor:chapple-euler}. For an ellipse the area is
$\pi\ell\beta/2$.
\end{proof}

For an incircle with center $I$ and radius $r$, the foci coincide and
$\Pi(I)=4Rr^2$ \cite[p.~390, Eq.~(4)]{Bataille}. Tran
\cite[Theorems~2.6 and~7.6(b)]{TranBicentric} proves invariance at the
incenter and classifies all points with constant distance product for
bicentric polygons. The forthcoming revision of \cite{MuradSiebeckMarden}
treats the corresponding question for cyclic polygons that admit
an analogous factorization of the vertex polynomial.

\paperbreak

\subsection{The orthocenter criterion}
Write $H$ and $G$ for the orthocenter and centroid, identifying points
with their complex coordinates. Then
\begin{equation}\label{eq:orth}
 3G=H=e_1=s+\overline q\lambda,\qquad
 S:=I_1=9-|H|^2,\qquad
 |H|^2=|s|^2+|q|^2+2\re(\overline{sq}\lambda).
\end{equation}
Indeed, $\re((z_2+z_3)\overline{(z_2-z_3)})=|z_2|^2-|z_3|^2=0$.
Thus $e_1$ lies on all three altitudes. Summing the squared chords
gives the second equality. Thus $H$ lies on the
circle centered at the reflection of $O$ in $M$ with radius $|q|$,
possibly on only part of that circle. It is fixed precisely when $q=0$.

\begin{proposition}\label{prop:criterion}
A function of $|H|^2$ with finite level sets is invariant precisely when
$sq=0$. Equivalently, the family is concentric $(a_1,a_2)=(a,-a)$ or
focal $(a_1,a_2)=(0,b)$, up to interchanging the foci. In general units,
if $c=|F_1F_2|/2$, then
\[
 I_1=9R^2-|OH|^2=
 \begin{cases}9R^2-c^4/R^2&\text{in the concentric case},\\
               9R^2-4c^2&\text{in the focal case}.
 \end{cases}
\]
There are at most two right triangles in any family and none if $sq=0$.
\end{proposition}
\begin{proof}
For $sq\ne0$ each value of $|H|^2$ is attained at most twice by
\eqref{eq:orth}. For $sq=0$ the two constant values are $|a|^4$ and
$|b|^2$, neither equal to $1$. A triangle is right exactly when $H\in\T$,
as also follows from \eqref{eq:cos} below. Scaling proves the formulas.
\end{proof}
The overlap $s=q=0$ gives $P_\lambda(Z)=Z^3-\lambda$ and $\ell=1$.
This proves the equilateral and quadratic assertions of Theorem~\ref{th:main}.

% ======================================================================
\section{Two formulas for the even powers}\label{sec:tools}
The first formula records the dependence on the foci. The second
expresses each $I_m$ in terms of the area and $I_1$. We continue to take $R=1$ unless indicated otherwise.

\begin{lemma}[Chord sums]\label{lem:chord}
For $z_1,\dots,z_n\in\T$ put $\sigma_k=\sum_{j=1}^n z_j^k$. For $m\ge1$,
\begin{equation}\label{eq:chord}
 \sum_{i<j}|z_i-z_j|^{2m}=
 \frac{n^2}{2}\binom{2m}{m}
 +\sum_{k=1}^m(-1)^k\binom{2m}{m-k}|\sigma_k|^2 .
\end{equation}
\end{lemma}
\begin{proof}
For $w=z_i/z_j$, expand the Laurent polynomial
\[
 (1-w)^m(1-w^{-1})^m
 =(-1)^mw^{-m}(1-w)^{2m}
 =\sum_{k=-m}^{m}(-1)^k\binom{2m}{m-k}w^k.
\]
The left side is $|z_i-z_j|^{2m}$. Sum over ordered pairs, use
$\sum_{i,j}(z_i/z_j)^k=|\sigma_k|^2$ and $\sigma_0=n$, and divide by two.
\end{proof}
This is a finite Fourier expansion of the chord kernel. For related
formulas at the roots of unity see \cite[Section~2]{Brauchart}.
For $n=3$ the left side is $I_m$. For $n>3$ it includes diagonals.

\begin{lemma}[Highest coefficient]\label{lem:top}
For triangles, $I_m$ is a Laurent polynomial in $\lambda$, supported
on exponents $-m,\ldots,m$, with
\begin{equation}\label{eq:top}
 [\lambda^m]I_m=(-1)^m\overline q^{\,m}
                         \overline{(a_1^m+a_2^m)} .
\end{equation}
\end{lemma}
\begin{proof}
Newton's identities give $\sigma_0=3$, $\sigma_1=e_1$, $\sigma_2=e_1^2-2e_2$ and
$\sigma_k=e_1\sigma_{k-1}-e_2\sigma_{k-2}+\lambda \sigma_{k-3}$ for $k\ge3$.
By induction $\sigma_k$ has degree at most $k$ and
$[\lambda^k]\sigma_k=\overline q^{\,k}$. At $\lambda=0$ the roots of
\eqref{eq:cubic} are $0,a_1,a_2$, so $\sigma_k(0)=a_1^k+a_2^k$ for $k>0$.
On $\T$, conjugating a polynomial reverses the exponents and conjugates
the coefficients. Only $|\sigma_m|^2$ can contribute to \eqref{eq:top}.
\end{proof}

\paperbreak

\subsection{The focal angle and the number of solutions}
An invariant $I_m$ has zero coefficient at $\lambda^m$. Thus either
$q=0$, so one focus is $O$, or
\begin{equation}\label{eq:angles}
 \left(\frac{a_1}{a_2}\right)^m=-1,\qquad
 \frac{a_1}{a_2}=\exp\!\left(\frac{(2j+1)\pi i}{m}\right),
 \qquad j=0,\ldots,m-1 .
\end{equation}
In the second case the foci are equidistant from $O$. The smaller angle
between the focal vectors is an odd multiple of $\pi/m$ in $(0,\pi]$.
Thus $m=2$ requires a right angle, $m=3$ permits $60^\circ$ or $180^\circ$,
and $m=4$ permits $45^\circ$ or $135^\circ$. These are necessary
conditions. Section~\ref{sec:variable} will rule out both angles for $m=4$.

If $I_m$ varies, a prescribed value $c$ occurs for at most $2m$
triangles. Indeed, $\lambda^m(I_m-c)$ is a nonzero polynomial of
degree at most $2m$, and each admissible root specifies one triangle.
Section~\ref{sec:constant} refines this bound when $I_1$ is constant.

\subsection{The area variable}
Let $x=|BC|^2$, $y=|CA|^2$, $z=|AB|^2$, $\Delta=[ABC]$, and set
$T=xy+yz+zx$, $U=xyz$. Heron's formula and $|AB||BC||CA|=4R\Delta$
give $4T=S^2+16\Delta^2$ and $U=16R^2\Delta^2$. For $R=1$ we obtain
\begin{align}
 I_0&=3,\qquad I_1=S,\qquad I_2=(S^2-U)/2,\label{eq:start}\\
 I_m&=S I_{m-1}-\tfrac14(S^2+U) I_{m-2}+U I_{m-3}\quad(m\ge3).
 \label{eq:rec}
\end{align}
Indeed, $x,y,z$ solve $X^3-SX^2+TX-U=0$.
Multiplying this equation by $X^{m-3}$ and summing over the three
roots gives \eqref{eq:rec}. By \eqref{eq:chord} and $e_2=\lambda\overline H$,
$I_2=27-4|H|^2+|H^2-2\lambda\overline H|^2$. Using $U=S^2-2I_2$ and $S=9-|H|^2$ gives
\begin{equation}\label{eq:area}
 U=27-18|H|^2-|H|^4+8\re(H^3/\lambda).
\end{equation}
Here and below $\re f$ denotes $(f+\overline f)/2$ on $\T$, extended
as a Laurent polynomial by $\overline\lambda=\lambda^{-1}$.

\begin{lemma}[Real-root test]\label{lem:real}
For $\lambda\in\T$, the cubic \eqref{eq:cubic} has three distinct roots
on $\T$ exactly when the right side of \eqref{eq:area} is positive.
\end{lemma}
\begin{proof}
For any three roots with product $\lambda\ne0$,
\[
 \prod_{i<j}\left(-\frac{(z_i-z_j)^2}{z_i z_j}\right)
 =-\frac{\prod_{i<j}(z_i-z_j)^2}{\lambda^2}
 =-\frac{\operatorname{disc}(P_\lambda)}{\lambda^2}.
\]
To evaluate this expression on $\T$, insert $e_1=H$,
$e_2=\lambda\overline H$, $e_3=\lambda$ into the cubic discriminant
\[
 e_1^2e_2^2-4e_2^3-4e_1^3e_3-27e_3^2+18e_1e_2e_3 .
\]
After division by $-\lambda^2$ the result is the right side of
\eqref{eq:area}. Thus its sign can be read from the three factors.

Distinct unit roots give a positive product
and repeated roots give zero. Otherwise the reciprocal conjugation
symmetry gives one unit root and a pair $r e^{i\theta},r^{-1}e^{i\theta}$
with $r>1$. The factor for this pair is negative and the other two are
complex conjugates, so the product is negative.
\end{proof}
For a hyperbola, the test determines when the vertices lie on
$\T$. The additional exclusion of asymptotic sidelines in
Section~\ref{sec:param} still applies.

\paperbreak

% ======================================================================
\section{An ellipse distinguished by the fourth powers}\label{sec:four}
\begin{theorem}\label{th:four}
For $R=1$, outside the equilateral family, $I_2$ is invariant precisely for the
ellipse which, up to a rotation about $O$, has foci $1\pm i$ and equation
\begin{equation}\label{eq:fourE}
 4(X-1)^2+\tfrac45 Y^2=1 .
\end{equation}
In this family $I_2=27$ and $S$ takes every value in $(3\sqrt{6},9]$
when all admissible parameters are used.
\end{theorem}
\begin{proof}
From \eqref{eq:start} and \eqref{eq:area},
\[
 I_2=27+|H|^4-4\re(H^3/\lambda).
\]
For $q=0$ this varies unless $s=0$. For $q\ne0$, Lemma~\ref{lem:top}
requires $a_1^2+a_2^2=0$. The two focal vectors have the same length
and are perpendicular. Rotate so that the foci are conjugate and
$s,q>0$. Then $s^2=2q$, and
\[
 \sigma_2=2s(q-1)\lambda+q^2\lambda^2,\qquad
 [\lambda]I_2=-4sq+2s(q-1)q^2=2sq(q-2)(q+1).
\]
Thus $q=2$, $s=2$, and \eqref{eq:axis} yields \eqref{eq:fourE}.
Conversely both positive coefficients vanish, as do their conjugates.
At $\lambda=-1$ the cubic is $Z^3+1$, giving $I_2=27$.

For $\lambda=e^{it}$, we have $S=1-8\cos t$ and $U=S^2-54$.
By Lemma~\ref{lem:real}, admissibility is equivalent to $S^2>54$.
Since $S\ge-7$, this gives the claimed range.
\end{proof}

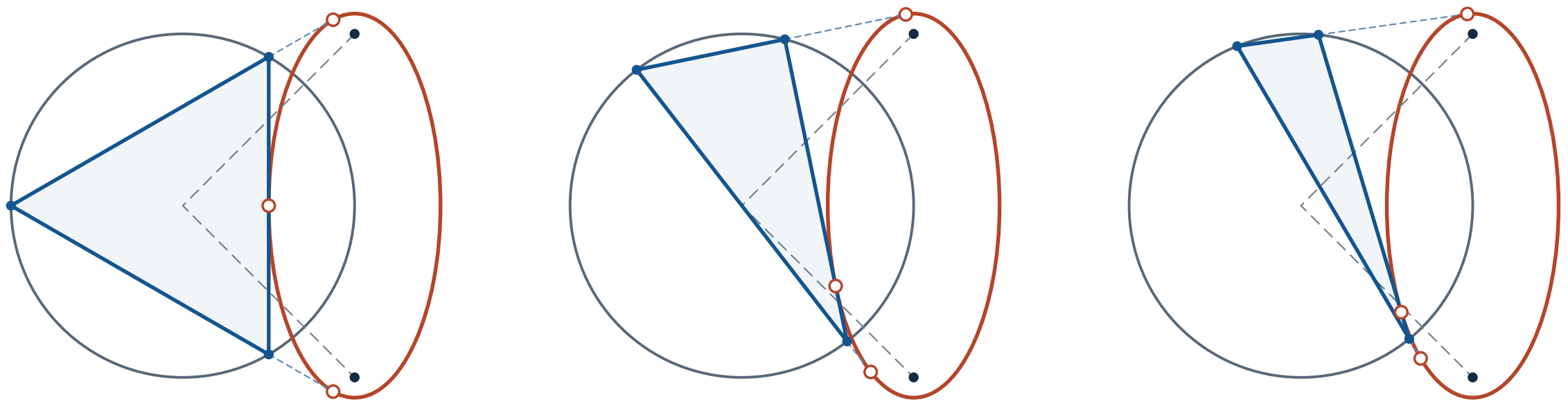
\begin{figure}[htbp]
\centering
\newcommand{\fourpanel}[7]{%
\begin{minipage}{.32\linewidth}\centering
\begin{tikzpicture}[geom,scale=1.64]
\path[use as bounding box](-1.13,-1.26)rectangle(1.64,1.26);
\draw[circ](0,0)circle(1);
\draw[caustic](1,0)ellipse(.5 and 1.118034);
\draw[aux] (1,1)--(0,0)--(1,-1);
\fill[ink](1,1)circle(.83pt) (1,-1)circle(.83pt);
\coordinate(A)at(#1);\coordinate(B)at(#2);\coordinate(C)at(#3);
\draw[extra](B)--(#5) (A)--(#6);
\draw[tri](A)--(B)--(C)--cycle;
\vertices{A,B,C}
\touchpt{#4}\touchpt{#5}\touchpt{#6}
\end{tikzpicture}
\panel{#7}
\end{minipage}}
\fourpanel{.5,-.866025}{.5,.866025}{-1,0}{.5,0}{.875,1.082532}{.875,-1.082532}{(a) Equilateral, $S=9$}\hfill
\fourpanel{.612372,-.790569}{.25,.968246}{-.612372,.790569}{.545876,-.467819}{.954124,1.113316}{.75,-.968246}{(b) Right, $S=8$}\hfill
\fourpanel{.63051,-.77618}{.10231,.99475}{-.37112,.92858}{.58402,-.62034}{.96881,1.11586}{.69717,-.88964}{(c) Obtuse, $S\approx7.553$}
\caption{Three triangles with $L_4=27$ tangent along their sidelines to the same ellipse. The dashed
focal radii form a right angle. Only the first triangle is equilateral.}
\label{fig:four}
\end{figure}

Figure~\ref{fig:four} illustrates the change of shape across the arc.
The right triangle occurs at $\cos t=-7/8$ and the obtuse example
at $t=145^\circ$.

Thus invariance of the fourth powers alone cannot be detected by
testing whether $O$ is the center or a focus. In ordinary units the
constant is $27R^4$, by homogeneity.

\begin{corollary}[A mixed invariant]
For arbitrary $R$ the expression
\[
 |AB|^4 + |BC|^4 + |CA|^4 + \frac{|AB|^2 |BC|^2 |CA|^2}{2R^2}
\]
is invariant precisely when the circumcenter is the center or a focus
of the conic.
\end{corollary}
\begin{proof}
By \eqref{eq:start} and scaling, the expression equals $L_2^2/2$.
Since $L_2>0$, Proposition~\ref{prop:criterion} gives the result.
\end{proof}

\paperbreak
\subsection{Simultaneous invariance and the area}\label{sec:joint}
Heron's identity gives a relation between the first two even power
sums and the unsigned area $\Delta$ for every triangle, in arbitrary units.
Indeed, $I_1=S$ and $I_2=S^2-2T$, so
\begin{equation}\label{eq:joint}
 16\Delta^2=4T-S^2=I_1^2-2I_2.
\end{equation}
Thus any two of $I_1,I_2,\Delta$ determine the third. In particular,
when $I_1$ is fixed, invariance of $I_2$ is equivalent to invariance
of $\Delta$.

\begin{proposition}[Simultaneous invariance]\label{prop:joint}
The sums $I_1$ and $I_2$ are simultaneously invariant on $\PP$ if
and only if $a_1=a_2=0$. In this case
\begin{equation}\label{eq:jointvalues}
 I_1=9R^2,\qquad I_2=27R^4,\qquad
 \Delta=\frac{3\sqrt3}{4}R^2 .
\end{equation}
\end{proposition}
\begin{proof}
Outside the equilateral family, Theorem~\ref{th:four} gives only one
configuration with invariant $I_2$, and $I_1$ varies there. Conversely,
if $a_1=a_2=0$, the cubic is $Z^3-\lambda$ in unit coordinates.
All three sides have length $\sqrt3 R$, giving \eqref{eq:jointvalues}.
\end{proof}

To deduce the area theorem of Dragovi\'c and Murad \cite{DM}, it remains
to exclude constant area when $I_1$ varies. The following argument uses
a repeated root of the vertex cubic at a parameter that need not be admissible.

\begin{theorem}[Area invariance]\label{th:area}
The area $\Delta$ is invariant on $\PP$ if and only if $\PP$ is the
equilateral family. Equivalently, the two conics are concentric circles
of radii $R$ and $R/2$.
\end{theorem}
\begin{proof}
Normalize $R=1$ and suppose $\Delta=\Delta_0>0$ throughout $\PP$.
By \eqref{eq:joint} and Lemma~\ref{lem:real}, the Laurent identity
\begin{equation}\label{eq:constantarea}
 16\Delta_0^2=I_1(\lambda)^2-2I_2(\lambda)
 =-\frac{\operatorname{disc}(P_\lambda)}{\lambda^2}
\end{equation}
holds for every $\lambda\in\CC\setminus\{0\}$, since it holds for
infinitely many admissible parameters.

Suppose $I_1$ varies. Then $q\ne0$ by \eqref{eq:orth}. Write
$P_\lambda=F-\lambda D$, where
\[
 F(Z)=Z(Z-a_1)(Z-a_2),\qquad
 D(Z)=(1-\overline{a_1}Z)(1-\overline{a_2}Z).
\]
The polynomial $W=F'D-FD'$ has degree four with leading coefficient
$\overline q$. Since $F,D$ are coprime, at a zero of $FD$ of multiplicity
$k$ the order of $W$ is exactly $k-1$. Each of $F,D$ has at most one
double zero and neither has a triple zero. Hence at most two zeros of
$W$, counted with multiplicity, lie on $FD=0$.

Choose a remaining zero $\xi$ and put $\lambda_*=F(\xi)/D(\xi)\ne0$.
Then $P_{\lambda_*}(\xi)=0$ and
$P'_{\lambda_*}(\xi)=W(\xi)/D(\xi)=0$. Evaluating
\eqref{eq:constantarea} at $\lambda_*$ gives $\Delta_0=0$, a
contradiction. Thus $I_1$ is constant, and \eqref{eq:joint} makes
$I_2$ constant as well. Proposition~\ref{prop:joint} proves both
the conclusion and its converse.
\end{proof}

\begin{corollary}\label{cor:fourareas}
Outside the equilateral family, at most four distinct triangles of
$\PP$ have any prescribed area. This bound is sharp.
\end{corollary}
\begin{proof}
For $R=1$ and a prescribed area $A_0$, the polynomial
$\lambda^2(I_1^2-2I_2-16A_0^2)$ has degree at most four by
Lemma~\ref{lem:top} and is nonzero by Theorem~\ref{th:area}.
Each admissible root determines one triangle. For sharpness take
foci $\pm a$ with $0<a<1$. All parameters $\lambda=e^{it}$ are
admissible, and \eqref{eq:area} gives
\[
 16\Delta^2=27-18a^4-a^8-8a^6\cos(2t).
\]
Each intermediate area occurs for exactly four values of $t\in[0,2\pi)$.
\end{proof}

\paperbreak

% ======================================================================
\section{The exceptional sixth powers}\label{sec:six}
At $S=4R^2$ the area drops out of the formula for $I_3$.
A factorization lets us recover this value of $S$ from $I_3$ alone.

\begin{lemma}\label{lem:factor}
For a triangle of circumradius $R$ and area $\Delta$,
\begin{equation}\label{eq:factor}
 4(I_3-16R^6)=(S-4R^2)
 (S^2+4R^2 S+16R^4-48\Delta^2).
\end{equation}
In particular, $I_3=16R^6$ if and only if $|OH|=\sqrt5\,R$.
\end{lemma}
\begin{proof}
By Newton's identity and the formulas for $T,U$,
\begin{equation}\label{eq:third}
 I_3=S^3-3ST+3U=\tfrac14 S^3+12(4R^2-S)\Delta^2.
\end{equation}
Subtracting $16R^6$ gives \eqref{eq:factor}. By Heron's identity,
\[
 S^2-48\Delta^2=4(S^2-3T)
 =2\big((x-y)^2+(y-z)^2+(z-x)^2\big)\ge0.
\]
This is Weitzenb\"ock's inequality $S\ge4\sqrt3\,\Delta$ in squared
form. The second factor in \eqref{eq:factor} is therefore at least
$4R^2S+16R^4>0$. Now use $S=9R^2-|OH|^2$.
\end{proof}

\begin{theorem}\label{th:six}
Outside the equilateral family, $I_3$ is invariant precisely for
the concentric ellipse and the focal hyperbola of
Theorem~\ref{th:main}\textup{(iii)}.
\end{theorem}
\begin{proof}
Take $R=1$ and suppose $I_3=c_0$ on $\PP$. By \eqref{eq:orth} and
\eqref{eq:area}, $S$ and $U=16\Delta^2$ are Laurent polynomials in
$\lambda$. Since \eqref{eq:factor} holds at infinitely many parameters,
clearing denominators gives the identity
\[
 4(c_0-16)=(S-4)(S^2+4S+16-3U)\qquad(\lambda\ne0).
\]
Suppose $sq\ne0$. Then
\[
 \lambda(S-4)=-\overline{sq}\lambda^2+(5-|s|^2-|q|^2)\lambda-sq
\]
is a quadratic with nonzero constant term. At either root $S=4$,
so the identity gives $c_0=16$, even if that root does not represent
a real triangle. On the real family Lemma~\ref{lem:factor} now forces
$S=4$ throughout, contradicting Proposition~\ref{prop:criterion}.

Thus $sq=0$ and $S$ is constant. Since the area varies by Theorem~\ref{th:area},
the coefficient of $\Delta^2$ in \eqref{eq:third} must vanish. Hence $S=4$
and $|H|^2=5$. For foci $\pm a$ we get $|a|^4=5$, giving semiaxes
$\varphi$ and $1/\varphi$ by \eqref{eq:axis}. For foci $0,b$ we get
$|b|^2=5$, giving a hyperbola with semiaxes $1/2$ and $1$.
Conversely, both configurations give $S=4$ and $I_3=16$.
Section~\ref{sec:real} exhibits members of each family.
\end{proof}

\begin{corollary}[Focal characterization of the sixth-power level]\label{cor:equal}
Suppose $I_1$ is constant on $\PP$ and let $F$ be a focus of $\D$
distinct from $O$. Then
\begin{equation}\label{eq:focal-test}
 \Pi(F)=R\,\bigl|R^2-|OH|^2\bigr|,
 \qquad I_3=16R^6\ \Longleftrightarrow\ \Pi(F)=4R^3.
\end{equation}
For a concentric ellipse, $I_3=16R^6$ is also equivalent to
$\operatorname{Area}(\D)=\pi R^2$.
\end{corollary}
\begin{proof}
Put $d=|OF|$. By \eqref{eq:axis} and \eqref{eq:orth}, in the concentric
case $\ell=(R^2+d^2)/R$ and $|OH|=d^2/R$. In the focal case $\ell=R$
and $F=H$. In either case Corollary~\ref{cor:focal-distance-product} gives
\[
 \Pi(F)=\ell\,|R^2-d^2|=R\,\bigl|R^2-|OH|^2\bigr|.
\]
This equals $4R^3$ exactly when $|OH|^2=5R^2$. Apply Lemma~\ref{lem:factor}.
For a concentric ellipse both focal products equal
$4R\operatorname{Area}(\D)/\pi$ by Corollary~\ref{cor:focal-distance-product}.
\end{proof}

\paperbreak

% ======================================================================
\section{Prescribed quadratic sums and rotations}\label{sec:rotation}
\subsection{A converse to the quadratic invariant}\label{sec:converse}
Fix a circle $\C(O,R)$ and prescribe $S=L_2$. The identity
$S=9R^2-|OH|^2$ fixes the length of $OH$ but leaves its direction
free. Can we rotate each triangle separately about $O$ to make all
the resulting triangles tangent along their sidelines to one ellipse?

The \emph{Chasles circles} of an ellipse with semiaxes $\alpha>\beta$
are concentric with it and have radii $\alpha+\beta$ and $\alpha-\beta$.
Barisien \cite{Barisien} asked for the orthocenter locus when the
circumcircle is the larger of these. Lemaire
\cite[Sec.~37]{Lemaire} gave the semiaxes for both acute and obtuse
triangles and described the rotation of the ellipse for fixed $O,H$.
See also \cite{MuradSiebeckMarden,DM}. We determine the rotations
for a prescribed sum.

\begin{theorem}[A prescribed quadratic sum]\label{th:level}
Let $\mathcal F_S$ consist of all nondegenerate unordered triangles on
$\C(O,R)$ with $L_2=S$, where $0<S<9R^2$ and $S\ne8R^2$.
Set $d=\sqrt{9R^2-S}$. There is a concentric ellipse $\EE_S$, unique
up to rotation, to which the three sidelines of each triangle in
$\mathcal F_S$ can be made tangent by rotating that triangle about $O$.
Its semiaxes and semifocal distance are
\begin{equation}\label{eq:level-axes}
 \alpha=\frac{R+d}{2},\qquad \beta=\frac{|R-d|}{2},\qquad
 c^2=\alpha^2-\beta^2=Rd.
\end{equation}
Fix an orientation of $\EE_S$ and denote its full Poncelet family
on $\C$ by $\PP_S$. For rotations $\mathcal R_\theta$ about $O$,
\begin{equation}\label{eq:level-union}
 \mathcal F_S=\bigcup_{0\le\theta<2\pi}\mathcal R_\theta(\PP_S).
\end{equation}
Each rotation orbit meets $\PP_S$ in exactly two triangles, related
by a half-turn about $O$.
\end{theorem}
\begin{proof}
Use unit coordinates and put $\delta=d/R\in(0,3)$.
The points $1,e^{i\theta},e^{-i\theta}$ with
$\cos\theta=(\delta-1)/2$ are distinct and sum to $\delta$.
Their orthocenter is at the prescribed distance, so $\mathcal F_S$
is nonempty. For every member, $H=e_1$ in these coordinates and
\[
 e_2=\lambda\overline{e_1},\qquad |e_2|=|e_1|=\delta.
\]
Prescribing $S$ therefore fixes the modulus of $e_2$. A rotation
allows us to choose its argument.

Take the major axis along the real axis. The ellipse in
\eqref{eq:level-axes} has normalized foci $\pm\sqrt\delta$ and
full major axis $1+\delta$. By Proposition~\ref{prop:param},
tangency is equivalent to $e_2=-\delta$, since this also gives
$e_1=-\delta\lambda$. Rotating each $z_j$ to $\rho z_j$ multiplies
$e_2$ by $\rho^2$. Thus the required rotations satisfy
\begin{equation}\label{eq:level-rotation}
 \rho^2=-\delta/e_2 .
\end{equation}
The two square roots have modulus one and differ by a sign. They
give distinct triangles because antipodal pairs cannot partition
three points. Conversely, $e_2=-\delta$ gives $L_2=R^2(9-\delta^2)=S$,
proving \eqref{eq:level-union}. Simple unit roots persist on an arc
by Remark~\ref{rem:reduction}, so $\PP_S$ is infinite.

For any concentric ellipse tangent to the sidelines of even one
member, its normalized foci $\pm a$ satisfy $e_2=-a^2$. Thus
$|a|^2=\delta$, and \eqref{eq:axis} forces \eqref{eq:level-axes}.
\end{proof}

The Chasles radii are $R$ and $d$, with $R$ the larger for acute
triangles and the smaller for obtuse ones. At $S=9R^2$ the triangles
are equilateral and share the incircle of radius $R/2$. At $S=8R^2$
they are right and the ellipse degenerates to a diameter.

The rotations are essential. For $d>0$ a common central conic for
all of $\mathcal F_S$ would force $e_1$ or $e_2$ to be fixed by
Proposition~\ref{prop:criterion} and \eqref{eq:param}. Rotating
a single triangle varies both.
\paperbreak

\subsection{From the concentric ellipse to the focal conic}
Instead of fixing $e_2$, we may fix $e_1=H$ by rotating each triangle.
For acute triangles this gives the MacBeath configuration studied by
Garcia and Reznik \cite[Theorems~3.1--3.2]{GRPoristic},
\cite[Theorem~6 and Fig.~6]{GR}. We take $R=1$ and also allow exterior foci.

\begin{proposition}[Concentric and focal families]\label{prop:rotate}
Let the concentric ellipse have foci $\pm a$, with $a\ne0$ and $|a|\ne1$.
Put $b=-\overline a^{\,2}$. The transformation
\begin{equation}\label{eq:map}
 w_j=\frac{z_j}{\lambda}
     =\frac{1-\overline a^{\,2}z_j^2}{z_j^2-a^2},
 \qquad \mu=\lambda^{-2}
\end{equation}
maps each triangle to a congruent one satisfying the focal equations
for $0,b$. The target is an ellipse for $|a|<1$ and a hyperbola for
$|a|>1$. After removing any images with an asymptotic sideline and their
preimages, the map on the full families is two-to-one.
\end{proposition}
\begin{proof}
The source cubic is $Z(Z^2-a^2)-\lambda(1-\overline a^{\,2}Z^2)$.
This gives the second expression for $w_j$. All three vertices undergo
the same rotation about $O$, so every side length is preserved.
Their elementary symmetric functions are
\[
 e_1(w)=b,\qquad e_2(w)=-a^2\lambda^{-2}=\overline b\mu,
 \qquad e_3(w)=\mu.
\]
These are \eqref{eq:param} for the focal pair. The sign of $K=1-|b|^2$ gives the conic type. For the inverse, either solution of
$\lambda^2=\mu^{-1}$ gives a triangle $z_j=\lambda w_j$. They are
antipodal and distinct. Proposition~\ref{prop:param} verifies the contacts.
The conjugate map $\overline{z_j/\lambda}=z_kz_\ell$ for
$\{j,k,\ell\}=\{1,2,3\}$ will reappear in Section~\ref{sec:product-triangles}.
\end{proof}

In ordinary units the focal conic has foci $O,H$, with $|OH|=d$.
Its semiaxes are $R/2$ and $\beta'=\sqrt{|R^2-d^2|}/2$ by
\eqref{eq:axis}. Thus $(\beta')^2=\alpha\beta$ in \eqref{eq:level-axes}.
For $d>R$ the asymptotes in principal coordinates are
$2\beta' X=\pm RY$. Their distance from the focus $(d/2,0)$ is
$\beta'$, so they cut $\C$ in two points each exactly when
$R<d<\sqrt5\,R$.

\begin{corollary}[Sharp bounds]\label{cor:bounds}
The full concentric and focal families exist precisely for
$|a|<\sqrt3$ and $|b|<3$, respectively, with the value $1$ excluded
in both inequalities. Their triangles are acute for modulus less than
$1$ and obtuse for modulus greater than $1$.
\end{corollary}
\begin{proof}
Distinct vertices give $|H|<3$, proving necessity since $|H|=|a|^2$
or $|b|$. Conversely, Theorem~\ref{th:level} gives the concentric
family for $0<|a|<\sqrt3$, $|a|\ne1$. Its image under \eqref{eq:map}
remains infinite, since each asymptote determines at most one chord
and $H$ fixes the third vertex. Zero gives the equilateral family.
The angle claim follows from \eqref{eq:cos}.
\end{proof}

\begin{theorem}[Rigidity of the rotation]\label{th:rotation}
Let two families on the same circle be distinct from the equilateral
family. If infinitely many rotations about $O$ each take some member
of the first to a member of the second, one family is concentric and
the other focal. Up to a fixed rotation of the target and interchange
of the families, every such match is given by \eqref{eq:map}.
\end{theorem}
\begin{proof}
Write $s',q'$ for the target data. A rotation $\rho\in\T$ gives
$H'=\rho H$ and $\lambda'=\rho^3\lambda$. By \eqref{eq:orth},
$s'-\rho s=\rho\lambda(\bar q-\overline{q'}\rho^2)$. Hence
\[
 |s'-\rho s|^2=|\bar q-\overline{q'}\rho^2|^2 .
\]
This Laurent identity holds for infinitely many $\rho$. The first
and second harmonics give $s'\bar s=q'\bar q=0$, and the constant
terms give $|s'|^2+|s|^2=|q'|^2+|q|^2$. Neither pair of data vanishes.
After interchange we have $s=q'=0$ and $|s'|=|q|$. Rotate the target
so that $s'=\bar q$. Then $\rho=1/\lambda$ as claimed.
\end{proof}

\paperbreak
\subsection{The exceptional sixth-power level}\label{sec:real}
\begin{corollary}[The golden ratio and the sixth power]\label{cor:golden-level}
A triangle on $\C(O,R)$ satisfies $L_6=16R^6$ if and only if it
can be rotated about $O$ so that its sidelines are tangent to the
concentric ellipse with semiaxes $\varphi R,R/\varphi$. Equivalently,
it can be rotated into the focal hyperbola family of
Theorem~\ref{th:main}\textup{(iii)}.
\end{corollary}
\begin{proof}
By Lemma~\ref{lem:factor}, $L_6=16R^6$ is equivalent to $S=4R^2$,
or $d=\sqrt5\,R$.
Theorem~\ref{th:level} gives $\alpha=(1+\sqrt5)R/2=\varphi R$
and $\beta=(\sqrt5-1)R/2=R/\varphi$. Both asymptotes of the focal
hyperbola are tangent to $\C$, so Proposition~\ref{prop:rotate}
applies without exclusions.
\end{proof}

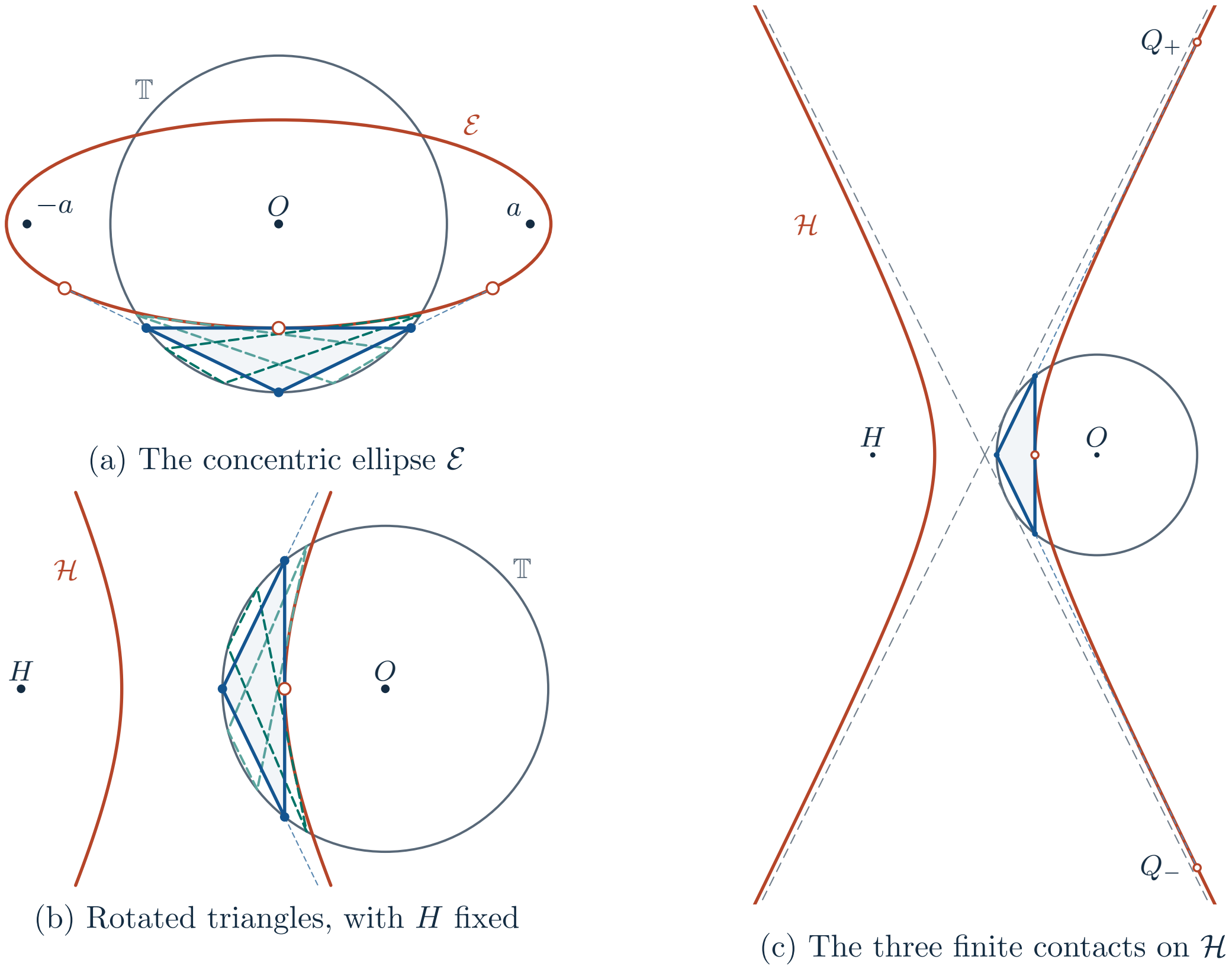
\begin{figure}[htbp]
\centering
\begin{minipage}[c]{.51\linewidth}\centering
\begin{tikzpicture}[geom,scale=1.88]
\path[use as bounding box](-1.73,-1.17)rectangle(1.73,1.15);
\draw[circ](0,0) circle(1);
\draw[caustic](0,0) ellipse (1.618034 and .618034);
\coordinate(A)at(0,-1);\coordinate(B)at(.786151,-.618034);
\coordinate(C)at(-.786151,-.618034);
\draw[other,jade!64] (-.839437,-.543457)--(.324049,-.94604)--(.671368,-.741124)--cycle;
\draw[other] (-.671368,-.741124)--(-.324049,-.94604)--(.839437,-.543457)--cycle;
\draw[extra](B)--(1.27202,-.381966) (C)--(-1.27202,-.381966);
\draw[tri](A)--(B)--(C)--cycle;
\vertices{A,B,C}
\pt{0,0}{above}{O}
\pt{1.495349,0}{above left}{a}
\pt{-1.495349,0}{above right}{-a}
\touchpt{0,-.618034}\touchpt{1.27202,-.381966}\touchpt{-1.27202,-.381966}
\node[conic]at(1.15,.59){$\EE$};
\node[slate]at(-.8,.8){$\T$};
\end{tikzpicture}
\panel{(a) The concentric ellipse $\EE$}
\vspace{2mm}

\begin{tikzpicture}[geom,scale=1.82]
\path[use as bounding box](-2.44,-1.17)rectangle(1.13,1.17);
\draw[circ](0,0) circle(1);
\draw[caustic,samples=75,domain=-1.02:1.02,variable=\u]
 plot({-1.118034+.5*cosh(\u)},{sinh(\u)});
\draw[caustic,samples=75,domain=-1.02:1.02,variable=\u]
 plot({-1.118034-.5*cosh(\u)},{sinh(\u)});
\draw[other,jade!64] (-.786151,-.618035)--(-.966340,-.257267)--(-.483577,.875302)--cycle;
\draw[other] (-.786151,.618035)--(-.966340,.257267)--(-.483577,-.875302)--cycle;
\draw[extra](-.618034,.786151)--(-.41,1.21432)
 (-.618034,-.786151)--(-.41,-1.21432);
\coordinate(A)at(-1,0);\coordinate(B)at(-.618034,-.786151);
\coordinate(C)at(-.618034,.786151);
\draw[tri](A)--(B)--(C)--cycle;
\vertices{A,B,C}
\pt{0,0}{above}{O}\pt{-2.236068,0}{above}{H}
\touchpt{-.618034,0}
\node[conic]at(-1.96,.73){$\HH$};
\node[slate]at(.84,.74){$\T$};
\end{tikzpicture}
\panel{(b) Rotated triangles, with $H$ fixed}
\end{minipage}\hfill
\begin{minipage}[c]{.47\linewidth}\centering
\begin{tikzpicture}[geom,scale=1.12]
\path[use as bounding box](-3.59,-4.52)rectangle(1.56,4.52);
\begin{scope}
\clip(-3.54,-4.48)rectangle(1.52,4.48);
\draw[circ](0,0)circle(1);
\foreach \i in {-1,1}{
\draw[aux](-1.118034,0)--(1.3,{\i*4.836})
 (-1.118034,0)--(-3.54,{-\i*4.843932});
\draw[caustic,samples=150,domain=-2.25:2.25,variable=\u]
 plot({-1.118034+\i*.5*cosh(\u)},{sinh(\u)});}
\end{scope}
\coordinate(A)at(-1,0);\coordinate(B)at(-.618034,-.786151);
\coordinate(C)at(-.618034,.786151);
\draw[tri](A)--(B)--(C)--cycle;
\draw[extra](B)--(1,-4.116342) (C)--(1,4.116342);
\vertices{A,B,C}
\pt{0,0}{above}{O}
\pt{-2.236068,0}{above}{H}
\touchpt{-.618034,0}\touchpt{1,4.116342}\touchpt{1,-4.116342}
\node[left]at(.94,4.116342){$Q_+$};
\node[left]at(.94,-4.116342){$Q_-$};
\node[conic]at(-2.9,2.3){$\HH$};
\end{tikzpicture}
\panel{(c) The three finite contacts on $\HH$}
\end{minipage}
\caption{In (a) the solid triangle has $t=90^\circ$ and the dashed ones
$t=86^\circ,94^\circ$. Rotating each by $-t$ gives (b). Panel (c)
shows the distant contacts and the asymptotes tangent to $\T$.}
\label{fig:rotation}
\end{figure}

Take $R=1$, $a=\sqrt[4]{5}$ and $b=-\sqrt5$. At $\lambda=i$ the vertices
\begin{equation}\label{eq:example}
 z_1=-i,\qquad z_2=\sqrt{\varphi^{-1}}-\varphi^{-1}i,\qquad
 z_3=-\sqrt{\varphi^{-1}}-\varphi^{-1}i
\end{equation}
have modulus one, sum $-i\sqrt5$ and product $i$. For $\lambda=e^{it}$,
\eqref{eq:area} gives $U=-88-40\sqrt5\cos(2t)$. By Lemma~\ref{lem:real}
the admissible arcs are given by
\begin{equation}\label{eq:arcs}
 \cos(2t)<-\frac{11}{5\sqrt5}.
\end{equation}
Each of the two arcs about $\pm i$ maps bijectively to the same arc
about $\mu=-1$ under \eqref{eq:map} (Figure~\ref{fig:rotation}).

\paperbreak

% ======================================================================
\section{Higher even powers when the quadratic sum is fixed}\label{sec:constant}

Suppose $R=1$ and $sq=0$, with $(s,q)\ne(0,0)$. Proposition~\ref{prop:criterion}
fixes $S=I_1$ and Theorem~\ref{th:area} ensures that $U=16\Delta^2$
varies. The recurrence \eqref{eq:rec} therefore expresses $I_m$ as a
polynomial in one variable. Determining its degree explains the
exception at $m=3$ and shows why it cannot recur.

\begin{proposition}[Degree in the squared area]\label{prop:constant}
Assume \(R=1\) and that \(S=I_1\) is constant on a non-equilateral Poncelet family. Write $d_m=\deg_U I_m$. For $k\ge1$,
\[
 d_{2k}=k,\qquad
 d_{2k+1}=\begin{cases}k&\text{if }S\ne4,\\ k-1&\text{if }S=4.\end{cases}
\]
Thus the only invariants among the $I_m$ with $m\ge1$ are $I_1$
and, when $S=4$, $I_3$.
\end{proposition}
\begin{proof}
We use a generating function to isolate each power of $U$. Since
$4T=S^2+U$, the cubic for the squared sides gives

\[
 (1-xt)(1-yt)(1-zt)
 =1-St+Tt^2-Ut^3
 =(1-St/2)^2+\tfrac14 Ut^2(1-4t).
\]
The series $-\log(1-u)=\sum_{m\ge1}u^m/m$ explains the usefulness
of this factorization. Taking the negative logarithm on the left gives
\[
 -\log(1-xt)-\log(1-yt)-\log(1-zt)
 =\sum_{m\ge1}\frac{x^m+y^m+z^m}{m}t^m .
\]
On the right, factor out $(1-St/2)^2$ and put
$D_S(t)=(1-4t)/(1-St/2)^2$. As formal power series we obtain
\[
 \sum_{m\ge1}\frac{I_m}{m}t^m
 =-2\log(1-St/2)-\log\!\left(1+\tfrac14 Ut^2D_S(t)\right).
\]
Only the second logarithm contains $U$. Its term in $U^j$ carries
a factor $t^{2j}$, leaving $m-2j$ powers of $t$ to be supplied by
$D_S(t)^j$. Comparing coefficients of $U^jt^m$ gives, for $1\le j\le\lfloor m/2\rfloor$,
\begin{equation}\label{eq:coeff}
 [U^j]I_m=\frac{m(-1)^j}{j\,4^j}\,[t^{m-2j}]D_S(t)^j .
\end{equation}
Thus $d_m\le\lfloor m/2\rfloor$. To test for cancellation at $j=k$
we need only the constant and linear terms of

$D_S(t)=1+(S-4)t+O(t^2)$. Consequently
\[
 [U^k]I_{2k}=\frac{2(-1)^k}{4^k},\qquad
 [U^k]I_{2k+1}=\frac{(-1)^k(2k+1)}{4^k}(S-4).
\]
The even index always attains the degree bound. At an odd index the
top term disappears precisely for $S=4$.

In that case $I_3=16$ by \eqref{eq:third}. For $k\ge2$, take $j=k-1$
in \eqref{eq:coeff}. Now $m-2j=3$, and
\[
 D_4(t)=1-4t^2-16t^3+O(t^4),\qquad
 [t^3]D_4(t)^{k-1}=-16(k-1).
\]
Indeed, the cubic term must come from one of the $k-1$ factors,
as there is no linear term. Hence
$[U^{k-1}]I_{2k+1}=16(-1)^k(2k+1)/4^{k-1}\ne0$.
This proves the degree formula. Each area occurs at most four times
by Corollary~\ref{cor:fourareas}. Thus $U$ takes infinitely many
values and every polynomial in $U$ of positive degree varies.
\end{proof}

\paperbreak
\subsection{How often can a value occur?}
The degree drop affects every odd index from $3$ onward. Only at
$m=3$ does it reduce the degree to zero. Table~\ref{tab:degree}
lists the first few degrees, with $m$ indexing the exponent $2m$.

\begin{table}[htbp]
\caption{Degrees of $I_m=L_{2m}$ as polynomials in $U$ for fixed $S$.}
\label{tab:degree}
\centering\renewcommand{\arraystretch}{1.18}
\begin{tabular*}{.93\linewidth}{@{\extracolsep{\fill}}l*{11}{c}@{}}
\toprule
$m$ & 1&2&3&4&5&6&7&8&9&10&11\\\midrule
$S\ne4$ &0&1&1&2&2&3&3&4&4&5&5\\
$S=4$ &0&1&0&2&1&3&2&4&3&5&4\\
\bottomrule
\end{tabular*}
\end{table}

To count triangles with the same value of $I_m$, we need the dependence
of $U$ on $\lambda$. Substituting the two focal configurations into
\eqref{eq:area} gives
\begin{equation}\label{eq:area2}
 U=\begin{cases}
 27-18|a|^4-|a|^8-8\re(\overline a^{\,6}\lambda^2),
       &(a_1,a_2)=(a,-a),\\
 27-18|b|^2-|b|^4+8\re(b^3/\lambda),
       &(a_1,a_2)=(0,b).
 \end{cases}
\end{equation}
The order of a Laurent polynomial is the largest absolute exponent
with nonzero coefficient. Thus $U$ has order two in the concentric
case and one in the focal case.
The highest harmonic of $U^{d_m}$ cannot be canceled by a lower
power of $U$. This gives an exact order and a bound on the number
of triangles realizing any prescribed value.

\begin{corollary}\label{cor:level}
Under the hypotheses of Proposition~\ref{prop:constant}, suppose $d_m>0$.
Then $I_m$ has order $2d_m$ in a concentric family and $d_m$ in a
focal family. A prescribed value occurs for at most $4d_m$ and $2d_m$
unordered triangles, respectively.
\end{corollary}
\begin{proof}
If $I_m$ has order $r$, then $\lambda^r(I_m-c)$ is a nonzero
polynomial of degree at most $2r$. Each admissible root determines
one unordered triangle by \eqref{eq:cubic}.
\end{proof}

\subsection{The two sixth-power families}
For the ellipse with semiaxes $\varphi,\varphi^{-1}$ and its
corresponding focal hyperbola, substitution of $S=4$
into \eqref{eq:rec} gives
\begin{equation}\label{eq:examples}
\begin{aligned}
 I_1&=4,\qquad I_2=8-\tfrac12 U,\qquad I_3=16,\\
 I_4&=32+4U+\tfrac18 U^2,\qquad I_5=64+20U .
\end{aligned}
\end{equation}
By \eqref{eq:arcs} the full concentric family realizes precisely
$0<U\le40\sqrt5-88$. The rotation of Proposition~\ref{prop:rotate}
gives the same range for the hyperbola. In particular, both $I_4$
and $I_5$ increase strictly with the area, although $I_5$ has lower
degree in $U$. For example, writing $U_*=40\sqrt5-88$, we obtain
\[
 32<I_4\le32+4U_*+\tfrac18U_*^2,\qquad
 64<I_5\le64+20U_* .
\]
The missing lower endpoints correspond to collisions of two vertices,
whereas the upper endpoints occur at the isosceles examples in
Figure~\ref{fig:rotation}.

For each interior value of $U$, the equation for $\cos(2t)$ in
\eqref{eq:area2} gives four concentric triangles. The rotation pairs
them into two focal triangles. Thus each interior value of $I_5$ is
attained four times and twice, respectively, realizing both bounds
of Corollary~\ref{cor:level} for $d_5=1$.

\paperbreak

% ======================================================================
\section{Higher even powers when the quadratic sum varies}\label{sec:variable}
When $sq\ne0$, an invariant $I_m$ imposes a restriction on the angle
between the focal vectors. Under this restriction the area variable
becomes a quadratic polynomial in $S$. The third-order term in a
local expansion will contradict this degree bound for every $m\ge4$.

\begin{lemma}\label{lem:quadratic}
Suppose $sq\ne0$ and $I_m$ is constant for some $m\ge1$. After rotating the plane,
$a_2=\overline{a_1}$ and $s,q>0$. The number
\[
 d=\frac{s^2}{q}=2+\eta+\eta^{-1},\qquad \eta=a_1/a_2 ,
\]
is a real algebraic integer in $(0,4)$. There is a polynomial $P$ of
degree two such that
\begin{equation}\label{eq:quad}
 U=P(S),\qquad [S^2]P=4/d-1 .
\end{equation}
\end{lemma}
\begin{proof}
By \eqref{eq:top}, $\eta^m=-1$. In particular the foci have equal
moduli, so rotating their bisector to the positive real axis gives the
stated normalization. The values $\eta=1,-1$ are excluded by
$\eta^m=-1$ and $s\ne0$, respectively. If $\theta$ is the angle
between the focal vectors, then
$d=2+2\cos\theta=4\cos^2(\theta/2)\in(0,4)$.

Recall that an algebraic integer is a root of a monic polynomial
with integer coefficients. To see directly that $d$ has this property,
set $B_0(X)=2$, $B_1(X)=X$ and $B_{j+1}(X)=XB_j(X)-B_{j-1}(X)$.
Induction gives $B_j(d-2)=\eta^j+\eta^{-j}$. Thus $d$ is a root of
the monic integer polynomial $B_m(X-2)+2$.

Write $v=\lambda+\lambda^{-1}$. Then $S=9-s^2-q^2-sqv$.
In \eqref{eq:area}, the last term is
\[
 8\re(H^3/\lambda)=
 4\big((s^3+3sq^2)v+6s^2q+q^3(v^2-2)\big).
\]
Thus $U$ is a polynomial in $v$ with quadratic coefficient
$4q^3-s^2q^2$. Division by $(sq)^2$ gives \eqref{eq:quad}.
\end{proof}

For the fourth-power ellipse of Section~\ref{sec:four}, $d=q=2$
and $U=S^2-54$. In general we need only the leading coefficient of $P$.

\begin{theorem}[Higher powers when $I_1$ varies]\label{th:variable}
If the sum of the squared side lengths varies on $\PP$, then
$L_{2m}$ varies on $\PP$ for every integer $m\ge4$.
\end{theorem}
\begin{proof}
Suppose $I_m=C$ for some $m\ge4$. By Proposition~\ref{prop:criterion},
$sq\ne0$ and $S$ assumes infinitely many values. Lemma~\ref{lem:quadratic}
gives $U=P(S)$, so the squared sides are the three roots of
\begin{equation}\label{eq:sidecubic}
 u^3-Su^2+\tfrac14\big(S^2+P(S)\big)u-P(S)=0 .
\end{equation}
By \eqref{eq:start}--\eqref{eq:rec}, the sum of the $m$th powers of
these roots is a polynomial in $S$. It agrees with $C$ at infinitely
many values and hence agrees identically. This is the step that
allows us to consider arbitrarily large complex $S$, even though the
squared sides of a real triangle on $\T$ are bounded by $4$.

We examine the cubic near $S=\infty$. Two roots grow linearly with
$S$ and one stays bounded. Constancy of $I_m$ requires the $m$th
powers of the two large roots to cancel to high order. We will see
that this forces a cubic term in the rescaled area polynomial.

\paperbreak

\noindent\emph{Separating the three roots.}
Put $t=1/S$ and rescale the roots by $X=tx$, $Y=ty$, $Z=tz$.
If $P(S)=c_2S^2+c_1S+c_0$, then
\[
 V(t)=t^2P(1/t)=c_2+c_1t+c_0t^2,\qquad V(0)=4/d-1 .
\]
In particular $[t^3]V=0$. Multiplying \eqref{eq:sidecubic}
by $t^3$ gives the rescaled equation
\[
 w^3-w^2+\tfrac14(1+V(t))w-tV(t)=0 .
\]
At $t=0$ the left side is $w(w^2-w+1/d)$. The roots are distinct
because $0<d<4$, so they can be labeled holomorphically near zero.
Choose $Z(0)=0$. Then $X(0)+Y(0)=1$ and $X(0)Y(0)=1/d$.
Thus $x$ and $y$ have simple poles, whereas $z=Z/t$ extends across
zero. Since $XYZ=tV$, we obtain
\begin{equation}\label{eq:z0}
 z=\frac{V}{XY},\qquad z(0)=dV(0)=4-d .
\end{equation}

\noindent\emph{Cancellation of the two large powers.}
Multiplying $x^m+y^m+z^m=C$ by $t^m$ leaves
$X^m+Y^m=t^m(C-z^m)$. Since $Y(0)\ne0$ we can form $r=X/Y$ and write
\[
 r(t)^m+1=t^m\frac{C-z(t)^m}{Y(t)^m}=O(t^m).
\]
In particular $r_0=r(0)$ satisfies $r_0^m=-1$. Subtracting this value
and factoring the difference of powers gives
\[
 (r-r_0)\big(r^{m-1}+r^{m-2}r_0+\cdots+r_0^{m-1}\big)=O(t^m).
\]
The second factor tends to $m r_0^{m-1}\ne0$. Thus $r-r_0=O(t^m)$.
We can now remove the dependence on the order of the two large
roots. Since $r_0\ne0$, the symmetric expression
\begin{equation}\label{eq:ratio}
 D(t)=\frac{(X+Y)^2}{XY}=2+r+r^{-1}=d+O(t^m)
\end{equation}
has no terms of degrees $1,\ldots,m-1$. The constant term $D(0)=d$
follows from the sum and product of the two nonzero limiting roots.

\noindent\emph{Recovering the area.}
We now express $V$ through $D$ and the bounded root $z$.
Substituting $T=xy+z(S-z)$ and $U=xyz$ in $4T=S^2+U$ gives
\[
 (4-z)xy=(S-2z)^2 .
\]
Multiply by $t^2$ and use $XY=(1-tz)^2/D$, since $X+Y=1-tz$.
Solving for $z$ and then using $V=zXY$ yields the exact identities
\begin{align}
 z&=4-D\left(\frac{1-2tz}{1-tz}\right)^2,\label{eq:exact1}\\
 V&=\frac4D(1-tz)^2-(1-2tz)^2.\label{eq:exact2}
\end{align}
Both denominators are nonzero near $t=0$. In the second identity
every occurrence of $z$ is multiplied by $t$. Consequently, to find
the cubic coefficient of $V$ we only need the expansion of $z$
through degree two.

\paperbreak

\noindent\emph{The cubic coefficient.}
Since $m\ge4$, equation \eqref{eq:ratio} allows us to replace $D$
by $d$ through degree three. Write
$z=\zeta_0+\zeta_1t+\zeta_2t^2+O(t^3)$, with $\zeta_0=4-d$.
Using
\[
 \left(\frac{1-2u}{1-u}\right)^2=1-2u-u^2+O(u^3)
\]
in \eqref{eq:exact1} gives $z=4-d+2dtz+dt^2z^2+O(t^3)$.
Comparing the coefficients of $t$ and $t^2$, we find
\[
 \zeta_1=2d\zeta_0,\qquad
 \zeta_2=2d\zeta_1+d\zeta_0^2=d\zeta_0(3d+4).
\]
Equation \eqref{eq:exact2} now reads
\[
 V=\left(\frac4d-1\right)
   +\left(4-\frac8d\right)tz
   +\left(\frac4d-4\right)t^2z^2+O(t^4).
\]
Only the quadratic term of $z$ and the linear term of $z^2$ contribute
to the coefficient we seek. Substitution gives
\begin{align*}
 [t^3]V
 &=\left(4-\frac8d\right)\zeta_2
       +2\left(\frac4d-4\right)\zeta_0\zeta_1\\
 &=4(4-d)(7d^2-22d+8).
\end{align*}
But $V$ has degree at most two and $d<4$. We must therefore have
\begin{equation}\label{eq:obstruction}
 7d^2-22d+8=0.
\end{equation}
This quadratic has discriminant $260$, which is not a rational square.
It is irreducible over $\mathbb Q$, so the monic minimal polynomial
of $d$ would be $X^2-(22/7)X+8/7$. By Gauss's lemma, the monic
minimal polynomial over $\mathbb Q$ of an algebraic integer has integer
coefficients.
This contradicts Lemma~\ref{lem:quadratic}.
\end{proof}

\begin{remark}
The coefficient of $t^3$ is the first one forced to vanish by the degree bound on $V$.
The restriction $m\ge4$ ensures that replacing $D$ by $d$ leaves
this coefficient unchanged. For $m=2$ or $3$, the error in
\eqref{eq:ratio} can contribute to the cubic term.
\end{remark}

\begin{remark}[The focal angle]
Geometrically, \eqref{eq:obstruction} would require the angle
$\theta=\angle F_1OF_2$ to satisfy
\[
 4\cos^2(\theta/2)=\frac{11\pm\sqrt{65}}{7}.
\]
Neither value is compatible with the angles in \eqref{eq:angles}.
For the eighth power one can see this directly. The angles
$45^\circ$ and $135^\circ$ give
$d=2\pm\sqrt2$, hence $d^2=4d-2$. The left side of
\eqref{eq:obstruction} reduces to $6(d-1)$, which is nonzero
in both cases. This illustrates why a vanishing highest Laurent
coefficient alone does not imply invariance.
\end{remark}

\paperbreak

% ======================================================================
\section{Real exponents and completion of the classification}\label{sec:continuation}

It remains to consider $p$ for which $p/2$ is not an integer.
We use analytic continuation along a closed path in the parameter
plane. The squared chords may be permuted and their powers may
acquire complex phases. If the sum is constant, positivity at the
initial triangle forces all the phase factors to equal one.

\begin{theorem}[Real exponents outside the even integers]\label{th:continuation}
If $L_p$ is invariant on $\PP$ for some $p\in\RR\setminus 2\mathbb Z$,
then $\D=\C(O,R/2)$ and every member of $\PP$ is equilateral.
\end{theorem}
\begin{proof}
Take $R=1$, set $\beta=p/2\notin\mathbb Z$ and suppose $L_p=C>0$.
For the roots of \eqref{eq:cubic} write
\begin{equation}\label{eq:complex-chords}
 X_{ij}=-\frac{(z_i-z_j)^2}{z_i z_j},\qquad
 X_{12}^{\beta}+X_{23}^{\beta}+X_{31}^{\beta}=C.
\end{equation}
At a parameter of $\PP$, the identity $\bar z_j=1/z_j$ gives
\[
 |z_i-z_j|^2=(z_i-z_j)(z_i^{-1}-z_j^{-1})=X_{ij}>0 .
\]
The rational expression for $X_{ij}$ continues the squared chord
off $\T$ without conjugating the moving roots. Locally,
a nonzero $X_{ij}$ has a holomorphic logarithm, and we interpret
$X_{ij}^{\beta}$ as $\exp(\beta\log X_{ij})$. At positive values we
start with the real logarithm.

\smallskip\noindent
\emph{Behavior at a collision.}
We will need the order of vanishing of a squared chord when two roots
coincide. Suppose $P_{\lambda_*}$ has a double root $a$ and a simple
root $b$. The simple root extends holomorphically to $v(\lambda)$.
Dividing out its factor and completing the square gives
\[
 P_\lambda(Z)=(Z-v)\big((Z-u)^2-\psi\big),
 \qquad v(\lambda_*)=b,\quad u(\lambda_*)=a,\quad \psi(\lambda_*)=0,
\]
with $u,v,\psi$ holomorphic. Differentiating in $\lambda$ at $Z=a$ gives
$(a-b)\psi'(\lambda_*)=(1-\overline{a_1}a)(1-\overline{a_2}a)\ne0$
by coprimality in Section~\ref{sec:param}. If $a\ne0$, the squared
chord $-4\psi/(u^2-\psi)$ between $u\pm\sqrt \psi$ thus has a simple zero.

This also describes a collision at $\lambda_*=0$, which we will use
below. When $a=0$ the denominator must be examined separately.

\smallskip\noindent
\emph{From a real family to a local identity.}
Choose a limit $\lambda_*\in\T$ of distinct parameters of $\PP$.
All limiting roots lie on $\T$. A triple root would make all sides tend
to zero, forcing $L_p$ to tend to zero or to infinity according to
the sign of $p$. Suppose instead that $z_1,z_2$ coalesce. The other two
squared chords approach the same positive number. Using one logarithm
near that number, the expression
\[
 F(\lambda)=C-X_{23}^{\beta}-X_{31}^{\beta}
\]
is unchanged when $\sqrt\psi$ is replaced by $-\sqrt\psi$. Its local
series contains only even powers of $\sqrt\psi$, so $F$ is holomorphic
in $\lambda$. Along our sequence $F=X_{12}^\beta>0$. Since $X_{12}$ has
a simple zero, $|F|$ is asymptotic to a positive constant times
$|\lambda-\lambda_*|^\beta$. A nonzero holomorphic function has
nonnegative integral order, a contradiction.

Thus the limiting roots are simple. The three squared chords are
nonzero and have positive limits. Choose local logarithms as above.
The identity theorem applied to the sequence now gives
\eqref{eq:complex-chords} on a whole neighborhood of $\lambda_*$.

\paperbreak

\noindent\emph{What happens after a loop.}
Take a parameter of $\PP$ in this neighborhood as base point.
Avoid $0$ and the zeros of the discriminant of $P_\lambda$. There
are only finitely many excluded points, since the discriminant is a
polynomial and is nonzero at the base point. Along any path in this
domain the roots remain distinct and nonzero. We can therefore continue
the roots, the squared chords, and their logarithms along the path.
The sum in \eqref{eq:complex-chords} continues as the constant $C$.

After a loop, the squared chords are permuted. If a chord returns
with squared length $x>0$, its continued logarithm is $\log x+2\pi i k$
for some integer $k$. Since $\beta$ is real, the returned power is
$x^\beta e^{2\pi i k\beta}$, of modulus $x^\beta$. Thus the three
returned powers $w_1,w_2,w_3$ satisfy
\[
 C=w_1+w_2+w_3=|w_1|+|w_2|+|w_3|.
\]
Equality in the triangle inequality forces all three values to be
positive real. In particular, if one squared chord returns to itself
and winds $n$ times about zero, its logarithm changes by $2\pi i n$.
Its power is multiplied by $e^{2\pi i n\beta}$, so
\begin{equation}\label{eq:winding}
 n\beta\in\mathbb Z .
\end{equation}
A single returning chord with $n=1$ or $-1$ would therefore force
$\beta$ to be an integer.
A simple zero or pole supplies exactly this winding number. In a local
coordinate $\tau$ the chord function then has the form
$\tau^{\pm1}g(\tau)$, where $g$ is holomorphic and nonzero near zero.
The factor $g$ has a single-valued local logarithm and contributes
no winding.

\smallskip\noindent
\emph{A loop near zero.}
Join the base point to a sufficiently small circle about zero, go
around it, and retrace the connecting path. For any chord that returns
to its initial branch on the small circle, the changes of logarithm
on the two connecting paths cancel. At $\lambda=0$ the roots are
$0,a_1,a_2$. There are three cases to consider.

\smallskip\noindent
\textit{Distinct nonzero foci.}
The branch through $0$ is $\lambda/q+O(\lambda^2)$ by \eqref{eq:cubic}.
Its squared chord with either other branch has a simple pole, hence
$n=-1$ after one positive turn.

\smallskip\noindent
\textit{Coincident nonzero foci.}
The squared chord of the coalescing pair has a simple zero by the
collision calculation. The two roots exchange places, but the chord
returns to itself with $n=1$.

\smallskip\noindent
\textit{Exactly one zero focus.}
Here $a=0$ is a double root. Set $\lambda=t^2$. Since $\psi'(0)\ne0$
and $u(0)=0$, a local choice of square root gives
\[
 u(t^2)\pm\sqrt{\psi(t^2)}=\pm\sqrt{\psi'(0)}\,t+O(t^2).
\]
The two roots therefore vanish simply in $t$. Their squared chords
with the third, nonzero root have
simple poles in $t$. One turn in $t$, hence two in $\lambda$, returns
each chord with $n=-1$.

In every case \eqref{eq:winding} forces $\beta\in\mathbb Z$.
The only remaining possibility is $a_1=a_2=0$.
\end{proof}

\begin{corollary}[Perimeter and area]\label{cor:perimeter}
The perimeter $L_1$ is constant on $\PP$ if and only if the area is
constant. Both conditions characterize the equilateral family, for
which $L_1=3\sqrt3\,R$ and $\Delta=3\sqrt3\,R^2/4$.
\end{corollary}
\begin{proof}
Apply Theorem~\ref{th:continuation} with $p=1$ and Theorem~\ref{th:area}. The common side length is $\sqrt3\,R$.
\end{proof}

\begin{proof}[Completion of the proof of Theorem~\ref{th:main}]
The equilateral case follows from the common side length $\sqrt3\,R$.
In every other case Theorem~\ref{th:continuation} forces $p=2m$ for
a positive integer $m$. Proposition~\ref{prop:criterion} settles $m=1$.
Theorems~\ref{th:four} and~\ref{th:six} settle $m=2$ and $m=3$,
respectively. For $m\ge4$, Proposition~\ref{prop:constant} rules out
invariance when $I_1$ is constant, and Theorem~\ref{th:variable} rules
it out when $I_1$ varies.
\end{proof}

\paperbreak

% ======================================================================
\section{The orthocenter circle and related invariants}\label{sec:geometry}
We now return to the geometry underlying the quadratic case. The
following results develop the orthocenter approach of \cite{Earlier}
and distinguish a circle containing a locus from the set of points
actually traced on it.

\subsection{Interchanging the two circles}
In unit coordinates let $\Gamma$ be the circle $|w-s|=|q|$ from
\eqref{eq:orth}, with $q\ne0$. Its radius in ordinary units is
$|OF_1|\,|OF_2|/R$. If $\Gamma$ is congruent to $\C$, then $|q|=1$. The foci lie
on opposite sides of $\T$, so $\D$ is a hyperbola.

\begin{proposition}\label{prop:exchange}
The pair $(\Gamma,\D)$ satisfies the same focal axis condition
\eqref{eq:axis} after normalization. Every real triangle inscribed in
$\Gamma$ and tangent along its sidelines to $\D$ has orthocenter
on $\C$. Existence of such a triangle requires a separate real
admissibility test.
\end{proposition}
\begin{proof}
Set $r=|q|$ and change coordinates to $(w-s)/r$. The new foci are
$-a_2/r,-a_1/r$, and
\[
 \left|1-\frac{\overline{a_2}a_1}{r^2}\right|
 =\left|1-\frac{1}{\overline{a_1}a_2}\right|=\frac{\ell}{r}.
\]
Thus the same conic meets the axis condition. By \eqref{eq:orth}, the
orthocenter in the original plane is
$s+r(-s/r+\overline q\mu/r^2)=\overline q\mu/r$, of modulus one.
\end{proof}

\begin{figure}[htbp]
\centering
\begin{minipage}{.475\linewidth}\centering
\begin{tikzpicture}[geom,scale=2.8]
\draw[circ](0,0)circle(1);
\draw[jade,densely dashed,line width=.8pt](0,0)circle(.666667);
\draw[caustic](0,0)ellipse(.833333 and .166667);
\draw[tri](-.650344,-.75964)--(.998829,.048378)--(-.925835,.377928)--cycle;
\draw[jade!95!black,line width=1pt,fill=jade,fill opacity=.06]
(-.645497,-.166667)--(0,-.666667)--(.645497,-.166667)--cycle;
\draw[jade,thin,densely dashed](-.645497,-.166667)--(-.806872,-.041667)
 (.645497,-.166667)--(.806872,-.041667);
\pt{0,0}{above}{O}
\fill[orbit](-.57735,-.333333)circle(0.62pt)node[left,orbit]{$H$};
\fill[jade](0,-1)circle(0.62pt)node[below,jade]{$H'$};
\node[jade]at(.39,.64){$\Gamma$};\node[slate]at(.8,.76){$\C$};
\node[conic]at(-.46,.217){$\D$};
\end{tikzpicture}
\panel{(a) $a^2=2/3$}
\end{minipage}\hfill
\begin{minipage}{.475\linewidth}\centering
\begin{tikzpicture}[geom,scale=2.8]
\path[use as bounding box](-1,-1.15)rectangle(1,1);
\draw[circ](0,0)circle(1);
\draw[jade,densely dashed,line width=.8pt](0,0)circle(.25);
\draw[caustic](0,0)ellipse(.625 and .375);
\draw[tri](-.414113,-.910226)--(.9899,.141769)--(-.780575,.625062)--cycle;
\pt{0,0}{above}{O}
\fill[orbit](-.204788,-.143394)circle(0.62pt)node[left,orbit]{$H$};
\node[jade]at(.323,.15){$\Gamma$};\node[slate]at(.8,.76){$\C$};
\node[conic]at(-.48,.35){$\D$};
\end{tikzpicture}
\panel{(b) $a^2=1/4$}
\end{minipage}
\caption{In (a) the blue triangle on $\C$ has $H\in\Gamma$ and the
green one on $\Gamma$ has $H'\in\C$. In (b) the entire disk bounded by
$\Gamma$ lies inside the ellipse, so no chord of $\Gamma$ is tangent.}
\label{fig:exchange}
\end{figure}
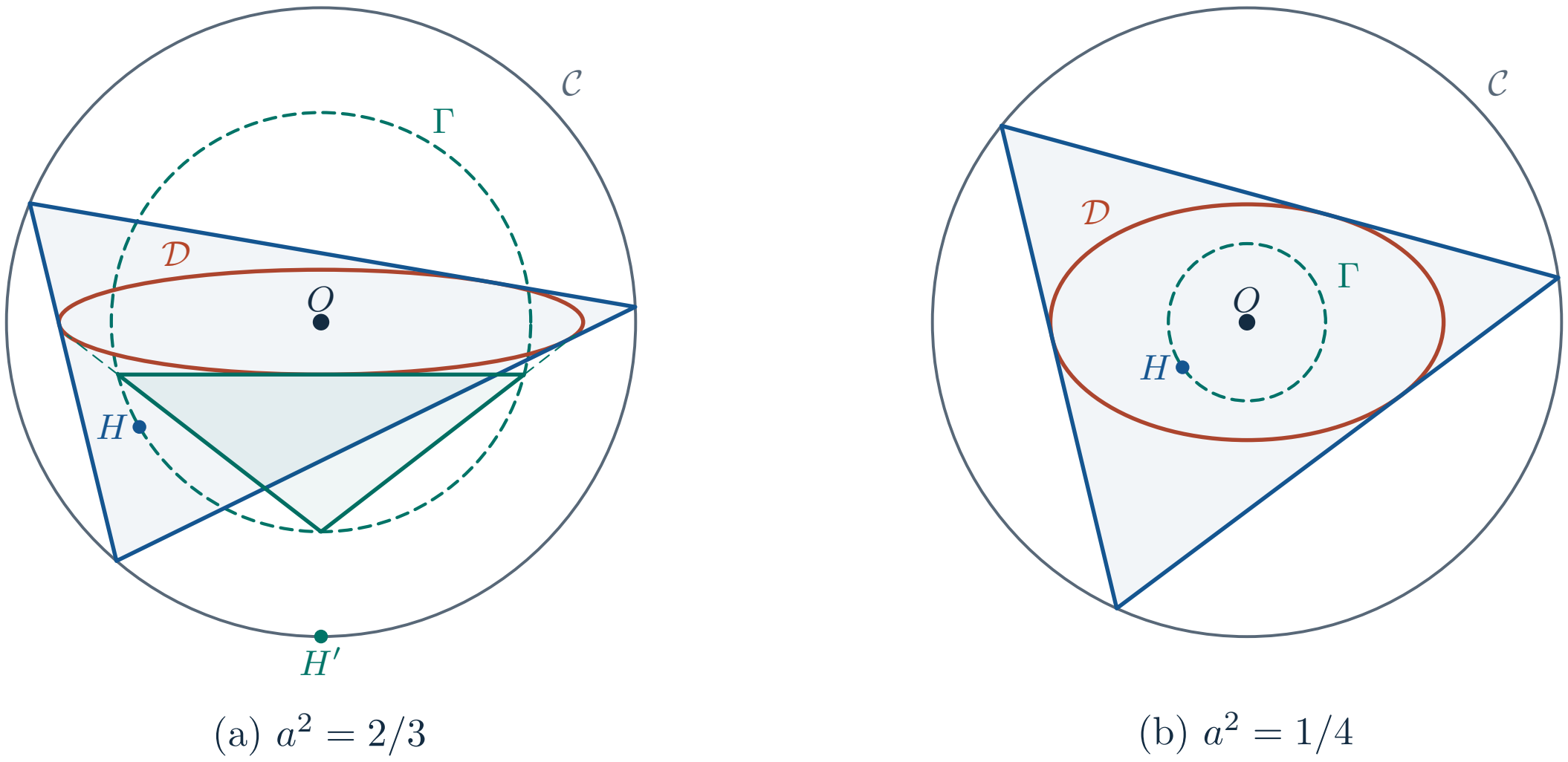

For the circle exchange of \cite[Corollary~3.2]{Earlier} to give
real triangles, Proposition~\ref{prop:tangent-fibers} requires at least
one tangent cutting $\Gamma$ in two points. For foci $\pm a$
with $0<a<1$, the new focal modulus is $1/a$, so the second family
exists exactly when $a>1/\sqrt3$ by Corollary~\ref{cor:bounds}.
Equivalently, the semiaxes of $\D$ satisfy Lemaire's condition
$\alpha>2\beta$ for the smaller Chasles circle \cite[Sec.~37]{Lemaire}.
For $a=1/2$, the radius of $\Gamma$ is $1/4$ and the minor semiaxis
of $\D$ is $3/8$. No line meeting $\Gamma$ can be tangent to $\D$
(Figure~\ref{fig:exchange}).

\paperbreak

\begin{corollary}[Involutive focal correspondence]\label{cor:involutive}
Let $q\ne0$ and write $\Gamma=\Gamma(O',R')$. Then $M$ is the
midpoint of $OO'$, $|O'F_1|=|OF_2|$, $|O'F_2|=|OF_1|$, and
\begin{equation}\label{eq:reciprocal-radii}
 RR'=|OF_1|\,|OF_2|=|O'F_1|\,|O'F_2| .
\end{equation}
With parallel coordinate axes, the change of normalization induces
the involution
\begin{equation}\label{eq:focal-involution}
 \mathcal J(s,q)=\left(-\frac{s}{|q|},\frac{1}{\overline q}\right).
\end{equation}
It reciprocates the normalized focal distances and preserves the
unoriented angle between the focal vectors.
\end{corollary}
\begin{proof}
By \eqref{eq:orth}, a half-turn about $M$ interchanges $O,O'$ and
$F_1,F_2$. This gives the distance relations, since $R'=R|q|$.
In unit coordinates the similarity $w\mapsto(w-s)/|q|$ gives
\begin{equation}\label{eq:reciprocal-foci}
 (a'_1,a'_2)=\frac{(-a_2,-a_1)}{|q|},\qquad
 a'_j=-\frac{q}{|q|}\frac{1}{\overline{a_j}} .
\end{equation}
The latter expression is inversion in $\T$ followed by a common
rotation. Taking the sum and product yields \eqref{eq:focal-involution}.
Since $|q'|=1/|q|$, applying $\mathcal J$ again recovers $(s,q)$.
\end{proof}

The similarity $w\mapsto(w-s)/|q|$ preserves angles and length
ratios. The involution acts on the focal data and need not give a
second real family (Figure~\ref{fig:exchange}(b)).

\subsection{Pairwise products and a family of tangent ellipses}
\label{sec:product-triangles}
In Section~\ref{sec:rotation} we used the argument of $e_2$
to orient a triangle. We now take its three summands as points of $\T$.

\begin{proposition}[The product triangle]\label{prop:product-reflection}
For a member of $\PP$ put $w_1=z_2z_3$, $w_2=z_3z_1$, $w_3=z_1z_2$.
The triangle with vertices $w_i$ is the reflection of the original
triangle in the diameter of angle $\frac12\arg\lambda$ modulo $\pi$.
Its orthocenter is $H'=q+\overline s\lambda$, so $|H'-q|=|s|$.
\end{proposition}
\begin{proof}
The map $z_i\mapsto\lambda\overline{z_i}=w_i$ is this reflection.
Now sum and apply \eqref{eq:param}.
\end{proof}

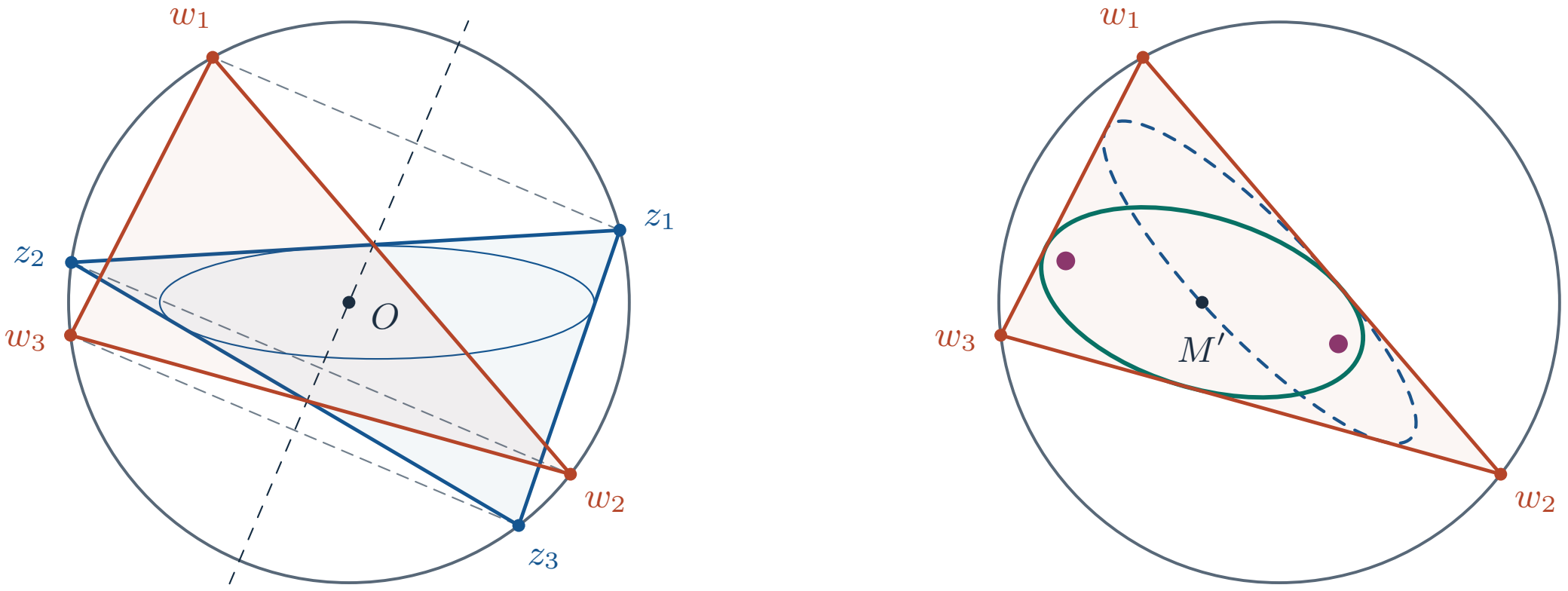
\begin{figure}[!ht]
\centering
\begin{minipage}[b]{.48\linewidth}\centering
\begin{tikzpicture}[geom,scale=2.46]
\path[use as bounding box](-1.32,-1.13) rectangle(1.32,1.15);
\draw[circ] (0,0) circle(1);
\draw[aux] (0.9662601,0.2575683)--(-0.4859415,0.8739913);
\draw[aux] (-0.9897841,0.1425746)--(0.7901213,-0.6129505);
\draw[aux] (0.6055861,-0.7957798)--(-0.9931115,-0.1171729);
\draw[orbit,line width=.9pt,fill=orbit,fill opacity=.048] (0.9662601,0.2575683)--(-0.9897841,0.1425746)--(0.6055861,-0.7957798)--cycle;
\draw[orbit,thin,rotate around={0:(0.1,0)}] (0.1,0) ellipse (0.775 and 0.2015564);
\draw[ink,dashed] (-0.4258969,-1.0033503)--(0.4258969,1.0033503);
\fill[orbit] (0.9662601,0.2575683) circle(.65pt);
\node[orbit,inner sep=.5pt] at (1.1111991,0.2962036) {$z_1$};
\fill[orbit] (-0.9897841,0.1425746) circle(.65pt);
\node[orbit,inner sep=.5pt] at (-1.1382517,0.1639608) {$z_2$};
\fill[orbit] (0.6055861,-0.7957798) circle(.65pt);
\node[orbit,inner sep=.5pt] at (0.696424,-0.9151468) {$z_3$};
\fill[ink] (0,0) circle(.65pt);
\node[ink,inner sep=.5pt] at (0.13,-0.05) {$O$};
\draw[conic,line width=.9pt,fill=conic,fill opacity=.048] (-0.4859415,0.8739913)--(0.7901213,-0.6129505)--(-0.9931115,-0.1171729)--cycle;
\fill[conic] (-0.4859415,0.8739913) circle(.65pt);
\node[conic,inner sep=.5pt] at (-0.5636921,1.01383) {$w_1$};
\fill[conic] (0.7901213,-0.6129505) circle(.65pt);
\node[conic,inner sep=.5pt] at (0.9165408,-0.7110225) {$w_2$};
\fill[conic] (-0.9931115,-0.1171729) circle(.65pt);
\node[conic,inner sep=.5pt] at (-1.1520094,-0.1359206) {$w_3$};
\end{tikzpicture}
\panel{(a) Reflection across a diameter}
\end{minipage}
\hfill
\begin{minipage}[b]{.48\linewidth}\centering
\begin{tikzpicture}[geom,scale=2.46]
\path[use as bounding box](-1.32,-1.13) rectangle(1.32,1.15);
\draw[circ] (0,0) circle(1);
\draw[orbit,dashed,line width=.8pt,rotate around={134:(-0.0694658,0.071934)}] (-0.0694658,0.071934) ellipse (0.775 and 0.2015564);
\draw[jade,line width=1.1pt,rotate around={-16.9216366:(-0.275,0)}] (-0.275,0) ellipse (0.5927485 and 0.3049988);
\fill[berry] (0.2112526,-0.1479354) circle(.95pt);
\fill[berry] (-0.7612526,0.1479354) circle(.95pt);
\fill[ink] (-0.275,0) circle(.65pt);
\node[ink,inner sep=.5pt] at (-0.275,-0.16) {$M'$};
\draw[conic,line width=.9pt,fill=conic,fill opacity=.048] (-0.4859415,0.8739913)--(0.7901213,-0.6129505)--(-0.9931115,-0.1171729)--cycle;
\fill[conic] (-0.4859415,0.8739913) circle(.65pt);
\node[conic,inner sep=.5pt] at (-0.5636921,1.01383) {$w_1$};
\fill[conic] (0.7901213,-0.6129505) circle(.65pt);
\node[conic,inner sep=.5pt] at (0.9165408,-0.7110225) {$w_2$};
\fill[conic] (-0.9931115,-0.1171729) circle(.65pt);
\node[conic,inner sep=.5pt] at (-1.1520094,-0.1359206) {$w_3$};
\end{tikzpicture}
\panel{(b) Two ellipses tangent to the sidelines}
\end{minipage}
\caption{For $s=0.20$, $q=-0.55$ and $\arg\lambda=134^\circ$,
the blue triangle reflects to the orange one. In (b) the dashed
ellipse is the reflection of $\D$. The solid ellipse has fixed center
$M'=q/2$ and moving foci (purple).}
\label{fig:product}
\end{figure}
\paperbreak

The reflected conic has center $\lambda\overline s/2$. Figure~\ref{fig:product}(b)
suggests a second conic with fixed center $M'=q/2$. Indeed, for
$\mu=\lambda^2$ and $b=s\lambda$ the symmetric sums of the $w_i$ are
\[
 e'_1=e_2=q+\overline b\mu,\qquad
 e'_2=\lambda e_1=b+\overline q\mu,\qquad e'_3=\mu .
\]
These are the symmetric equations for focal sum $q$ and product $b$.
The two centers add to $H'/2$, the nine-point center of the product
triangle. The centers coincide only when $\lambda\overline s=q$.

Roberts \cite[Example~133, pp.~66--67]{Roberts1882} studied concentric
conics having double contact with two fixed confocal conics. He found
a Cassini oval as their focal locus and a common director circle.
We show how a single Poncelet family realizes this configuration.
The \emph{director circle} of an ellipse is the locus of intersections
of perpendicular tangents. It has the same center as the ellipse
and squared radius $\alpha^2+\beta^2$ for semiaxes $\alpha,\beta$.

\begin{theorem}[A Poncelet realization of Roberts's family]
\label{th:product-cassini}
Let $\PP$ be the full Poncelet family for $\T$ and a strictly
nested ellipse $\D$. Put $k=|s|$ and denote by $Q$ the point $q$.
Every product triangle admits an ellipse centered at $M'=q/2$,
strictly inside $\T$ and tangent to its three sides, if and only if
$k+|q|<1$. In this case the foci of that ellipse $\EE_\lambda$ are the roots of
\begin{equation}\label{eq:product-foci}
 X^2-qX+s\lambda=0 .
\end{equation}
Together the foci trace the entire locus $|z|\,|z-q|=k$. The ellipses
have a common director circle
\[
 |z-q/2|^2=r_D^2,\qquad r_D^2=\frac{2+2k^2-|q|^2}{4}.
\]
They exhaust the ellipses strictly inside $\T$ that form a
$3$-Poncelet pair with $\T$ and have this director circle.
\end{theorem}
\begin{proof}
For a prescribed center $q/2$, the second symmetric equation forces
the focal product to equal $e'_2-\overline q\mu=s\lambda$. Conversely,
if both roots of \eqref{eq:product-foci} lie in the open disk, they
determine a nested ellipse by \eqref{eq:axis} and \cite{DGM}, and
Proposition~\ref{prop:param} gives all three tangencies.

Since the original ellipse is strictly nested, every
$\lambda\in\T$ occurs. Hence the roots together fill
$|z|\,|z-q|=k$, since for $s\ne0$ the inverse is $\lambda=z(q-z)/s$.
For $s=0$ the roots are $0,q$. The largest modulus on this locus is
\[
 \max |z|=\frac{|q|+\sqrt{|q|^2+4k}}{2}.
\]
Indeed $|z|(|z|-|q|)\le k$, with equality on the ray from $0$
through $q$ beyond or at $q$ (any ray if $q=0$). This maximum is
less than one exactly when $k+|q|<1$.

For any nested Poncelet ellipse with foci $f,g$, \eqref{eq:axis} gives
\[
 4(\alpha^2+\beta^2)
 =|1-\overline f g|^2+(1-|f|^2)(1-|g|^2)
 =2+2|fg|^2-|f+g|^2 .
\]
Here $f+g=q$ and $|fg|=k$, giving the asserted circle.
Conversely that circle fixes $f+g=q$ by its center and $|fg|=k$
by its radius. Thus $fg=s\lambda$ for some $\lambda\in\T$.
Equation~\eqref{eq:axis} fixes the major axis, so the ellipse is
exactly $\EE_\lambda$. For $s\ne0$ the foci determine the unique
parameter $\lambda=fg/s$.
\end{proof}

\smallskip\noindent\emph{The Cassini locus.}
The foci are $q/2\pm d$, where $d^2=q^2/4-s\lambda$. Thus $d^2$
runs around a circle with center $q^2/4$ and radius $k$. After
rotation and a change of phase, this is Roberts's focal equation.

\begin{figure}[!ht]
\centering
\begin{minipage}[b]{.319\linewidth}\centering
\begin{tikzpicture}[geom,scale=3.65]
\path[use as bounding box](-0.95,-.39) rectangle(0.33,.39);
\draw[slate!65,thin] (-0.9,0)--(0.28,0);
\draw[berry,line width=.92pt] (-0.1072687,0)
  .. controls (-0.1072687,-0.0118375) and (-0.1045641,-0.0235936) .. (-0.0999471,-0.0338844)
  .. controls (-0.09533,-0.0441752) and (-0.0889124,-0.0530259) .. (-0.081751,-0.0602412)
  .. controls (-0.0745896,-0.0674566) and (-0.0666823,-0.0730852) .. (-0.0586182,-0.0773542)
  .. controls (-0.0505542,-0.0816232) and (-0.0423188,-0.0845427) .. (-0.034215,-0.086356)
  .. controls (-0.0261112,-0.0881694) and (-0.0181321,-0.0888769) .. (-0.0104527,-0.088677)
  .. controls (-0.0027734,-0.0884772) and (0.004609,-0.087369) .. (0.0115788,-0.0855156)
  .. controls (0.0185486,-0.0836622) and (0.0251068,-0.0810627) .. (0.03117,-0.0778584)
  .. controls (0.0372332,-0.0746542) and (0.0428018,-0.0708447) .. (0.047813,-0.0665591)
  .. controls (0.0528241,-0.0622734) and (0.0572781,-0.0575114) .. (0.0611282,-0.0523955)
  .. controls (0.0649783,-0.0472795) and (0.0682246,-0.0418096) .. (0.0708346,-0.0361049)
  .. controls (0.0734445,-0.0304002) and (0.075418,-0.0244607) .. (0.0767359,-0.0184041)
  .. controls (0.0780537,-0.0123475) and (0.0787158,-0.0061737) .. (0.0787158,0)
  .. controls (0.0787158,0.0061737) and (0.0780537,0.0123475) .. (0.0767359,0.0184041)
  .. controls (0.075418,0.0244607) and (0.0734445,0.0304002) .. (0.0708346,0.0361049)
  .. controls (0.0682246,0.0418096) and (0.0649783,0.0472795) .. (0.0611282,0.0523955)
  .. controls (0.0572781,0.0575114) and (0.0528241,0.0622734) .. (0.047813,0.0665591)
  .. controls (0.0428018,0.0708447) and (0.0372332,0.0746542) .. (0.03117,0.0778584)
  .. controls (0.0251068,0.0810627) and (0.0185486,0.0836622) .. (0.0115788,0.0855156)
  .. controls (0.004609,0.087369) and (-0.0027734,0.0884772) .. (-0.0104527,0.088677)
  .. controls (-0.0181321,0.0888769) and (-0.0261112,0.0881694) .. (-0.034215,0.086356)
  .. controls (-0.0423188,0.0845427) and (-0.0505542,0.0816232) .. (-0.0586182,0.0773542)
  .. controls (-0.0666823,0.0730852) and (-0.0745896,0.0674566) .. (-0.081751,0.0602412)
  .. controls (-0.0889124,0.0530259) and (-0.09533,0.0441752) .. (-0.0999471,0.0338844)
  .. controls (-0.1045641,0.0235936) and (-0.1072687,0.0118375) .. (-0.1072687,0);
\draw[berry,line width=.92pt] (-0.5127313,0)
  .. controls (-0.5127313,0.0118375) and (-0.5154359,0.0235936) .. (-0.5200529,0.0338844)
  .. controls (-0.52467,0.0441752) and (-0.5310876,0.0530259) .. (-0.538249,0.0602412)
  .. controls (-0.5454104,0.0674566) and (-0.5533177,0.0730852) .. (-0.5613818,0.0773542)
  .. controls (-0.5694458,0.0816232) and (-0.5776812,0.0845427) .. (-0.585785,0.086356)
  .. controls (-0.5938888,0.0881694) and (-0.6018679,0.0888769) .. (-0.6095473,0.088677)
  .. controls (-0.6172266,0.0884772) and (-0.624609,0.087369) .. (-0.6315788,0.0855156)
  .. controls (-0.6385486,0.0836622) and (-0.6451068,0.0810627) .. (-0.65117,0.0778584)
  .. controls (-0.6572332,0.0746542) and (-0.6628018,0.0708447) .. (-0.667813,0.0665591)
  .. controls (-0.6728241,0.0622734) and (-0.6772781,0.0575114) .. (-0.6811282,0.0523955)
  .. controls (-0.6849783,0.0472795) and (-0.6882246,0.0418096) .. (-0.6908346,0.0361049)
  .. controls (-0.6934445,0.0304002) and (-0.695418,0.0244607) .. (-0.6967359,0.0184041)
  .. controls (-0.6980537,0.0123475) and (-0.6987158,0.0061737) .. (-0.6987158,0)
  .. controls (-0.6987158,-0.0061737) and (-0.6980537,-0.0123475) .. (-0.6967359,-0.0184041)
  .. controls (-0.695418,-0.0244607) and (-0.6934445,-0.0304002) .. (-0.6908346,-0.0361049)
  .. controls (-0.6882246,-0.0418096) and (-0.6849783,-0.0472795) .. (-0.6811282,-0.0523955)
  .. controls (-0.6772781,-0.0575114) and (-0.6728241,-0.0622734) .. (-0.667813,-0.0665591)
  .. controls (-0.6628018,-0.0708447) and (-0.6572332,-0.0746542) .. (-0.65117,-0.0778584)
  .. controls (-0.6451068,-0.0810627) and (-0.6385486,-0.0836622) .. (-0.6315788,-0.0855156)
  .. controls (-0.624609,-0.087369) and (-0.6172266,-0.0884772) .. (-0.6095473,-0.088677)
  .. controls (-0.6018679,-0.0888769) and (-0.5938888,-0.0881694) .. (-0.585785,-0.086356)
  .. controls (-0.5776812,-0.0845427) and (-0.5694458,-0.0816232) .. (-0.5613818,-0.0773542)
  .. controls (-0.5533177,-0.0730852) and (-0.5454104,-0.0674566) .. (-0.538249,-0.0602412)
  .. controls (-0.5310876,-0.0530259) and (-0.52467,-0.0441752) .. (-0.5200529,-0.0338844)
  .. controls (-0.5154359,-0.0235936) and (-0.5127313,-0.0118375) .. (-0.5127313,0);
\fill[berry] (0.0393292,-0.07299) circle(.68pt);
\fill[berry] (-0.6593292,0.07299) circle(.68pt);
\fill[ink] (0,0) circle(.39pt);
\fill[ink] (-0.62,0) circle(.39pt);
\node[ink,inner sep=.5pt] at (-0.62,-0.17) {$Q$};
\node[ink,inner sep=.5pt] at (0,0.17) {$O$};
\end{tikzpicture}
\panel{(a) $k<c^2$}
\end{minipage}
\hfill
\begin{minipage}[b]{.319\linewidth}\centering
\begin{tikzpicture}[geom,scale=3.65]
\path[use as bounding box](-0.95,-.39) rectangle(0.33,.39);
\draw[slate!65,thin] (-0.9,0)--(0.28,0);
\draw[berry,line width=.92pt] (-0.31,0)
  .. controls (-0.3004355,-0.0095645) and (-0.290871,-0.0191297) .. (-0.2811424,-0.0286107)
  .. controls (-0.2714139,-0.0380916) and (-0.2615213,-0.0474897) .. (-0.2513,-0.0566999)
  .. controls (-0.2410787,-0.06591) and (-0.2305282,-0.0749337) .. (-0.2194869,-0.0836232)
  .. controls (-0.2084457,-0.0923126) and (-0.1969122,-0.1006696) .. (-0.1847411,-0.1084774)
  .. controls (-0.1725699,-0.1162852) and (-0.1597582,-0.1235455) .. (-0.1462077,-0.1299452)
  .. controls (-0.1326571,-0.1363449) and (-0.1183626,-0.1418845) .. (-0.1033333,-0.1461354)
  .. controls (-0.0883041,-0.1503863) and (-0.0725326,-0.1533456) .. (-0.0562327,-0.1544837)
  .. controls (-0.0399328,-0.1556219) and (-0.0230969,-0.154929) .. (-0.0062633,-0.1518684)
  .. controls (0.0105703,-0.1488077) and (0.0274024,-0.1433603) .. (0.0432956,-0.1352004)
  .. controls (0.0591888,-0.1270404) and (0.0741267,-0.1161465) .. (0.0868818,-0.1027206)
  .. controls (0.099637,-0.0892947) and (0.1101738,-0.0733319) .. (0.1173744,-0.0557835)
  .. controls (0.1245749,-0.0382352) and (0.1284062,-0.0191291) .. (0.1284062,0)
  .. controls (0.1284062,0.0191291) and (0.1245749,0.0382352) .. (0.1173744,0.0557835)
  .. controls (0.1101738,0.0733319) and (0.099637,0.0892947) .. (0.0868818,0.1027206)
  .. controls (0.0741267,0.1161465) and (0.0591888,0.1270404) .. (0.0432956,0.1352004)
  .. controls (0.0274024,0.1433603) and (0.0105703,0.1488077) .. (-0.0062633,0.1518684)
  .. controls (-0.0230969,0.154929) and (-0.0399328,0.1556219) .. (-0.0562327,0.1544837)
  .. controls (-0.0725326,0.1533456) and (-0.0883041,0.1503863) .. (-0.1033333,0.1461354)
  .. controls (-0.1183626,0.1418845) and (-0.1326571,0.1363449) .. (-0.1462077,0.1299452)
  .. controls (-0.1597582,0.1235455) and (-0.1725699,0.1162852) .. (-0.1847411,0.1084774)
  .. controls (-0.1969122,0.1006696) and (-0.2084457,0.0923126) .. (-0.2194869,0.0836232)
  .. controls (-0.2305282,0.0749337) and (-0.2410787,0.06591) .. (-0.2513,0.0566999)
  .. controls (-0.2615213,0.0474897) and (-0.2714139,0.0380916) .. (-0.2811424,0.0286107)
  .. controls (-0.290871,0.0191297) and (-0.3004355,0.0095645) .. (-0.31,0);
\draw[berry,line width=.92pt] (-0.31,0)
  .. controls (-0.3195645,0.0095645) and (-0.329129,0.0191297) .. (-0.3388576,0.0286107)
  .. controls (-0.3485861,0.0380916) and (-0.3584787,0.0474897) .. (-0.3687,0.0566999)
  .. controls (-0.3789213,0.06591) and (-0.3894718,0.0749337) .. (-0.4005131,0.0836232)
  .. controls (-0.4115543,0.0923126) and (-0.4230878,0.1006696) .. (-0.4352589,0.1084774)
  .. controls (-0.4474301,0.1162852) and (-0.4602418,0.1235455) .. (-0.4737923,0.1299452)
  .. controls (-0.4873429,0.1363449) and (-0.5016374,0.1418845) .. (-0.5166667,0.1461354)
  .. controls (-0.5316959,0.1503863) and (-0.5474674,0.1533456) .. (-0.5637673,0.1544837)
  .. controls (-0.5800672,0.1556219) and (-0.5969031,0.154929) .. (-0.6137367,0.1518684)
  .. controls (-0.6305703,0.1488077) and (-0.6474024,0.1433603) .. (-0.6632956,0.1352004)
  .. controls (-0.6791888,0.1270404) and (-0.6941267,0.1161465) .. (-0.7068818,0.1027206)
  .. controls (-0.719637,0.0892947) and (-0.7301738,0.0733319) .. (-0.7373744,0.0557835)
  .. controls (-0.7445749,0.0382352) and (-0.7484062,0.0191291) .. (-0.7484062,0)
  .. controls (-0.7484062,-0.0191291) and (-0.7445749,-0.0382352) .. (-0.7373744,-0.0557835)
  .. controls (-0.7301738,-0.0733319) and (-0.719637,-0.0892947) .. (-0.7068818,-0.1027206)
  .. controls (-0.6941267,-0.1161465) and (-0.6791888,-0.1270404) .. (-0.6632956,-0.1352004)
  .. controls (-0.6474024,-0.1433603) and (-0.6305703,-0.1488077) .. (-0.6137367,-0.1518684)
  .. controls (-0.5969031,-0.154929) and (-0.5800672,-0.1556219) .. (-0.5637673,-0.1544837)
  .. controls (-0.5474674,-0.1533456) and (-0.5316959,-0.1503863) .. (-0.5166667,-0.1461354)
  .. controls (-0.5016374,-0.1418845) and (-0.4873429,-0.1363449) .. (-0.4737923,-0.1299452)
  .. controls (-0.4602418,-0.1235455) and (-0.4474301,-0.1162852) .. (-0.4352589,-0.1084774)
  .. controls (-0.4230878,-0.1006696) and (-0.4115543,-0.0923126) .. (-0.4005131,-0.0836232)
  .. controls (-0.3894718,-0.0749337) and (-0.3789213,-0.06591) .. (-0.3687,-0.0566999)
  .. controls (-0.3584787,-0.0474897) and (-0.3485861,-0.0380916) .. (-0.3388576,-0.0286107)
  .. controls (-0.329129,-0.0191297) and (-0.3195645,-0.0095645) .. (-0.31,0);
\fill[berry] (0.0717334,-0.1167076) circle(.68pt);
\fill[berry] (-0.6917334,0.1167076) circle(.68pt);
\fill[ink] (0,0) circle(.39pt);
\fill[ink] (-0.62,0) circle(.39pt);
\node[ink,inner sep=.5pt] at (-0.62,-0.084) {$Q$};
\node[ink,inner sep=.5pt] at (0,0.084) {$O$};
\end{tikzpicture}
\panel{(b) $k=c^2$}
\end{minipage}
\hfill
\begin{minipage}[b]{.319\linewidth}\centering
\begin{tikzpicture}[geom,scale=3.65]
\path[use as bounding box](-0.915,-.39) rectangle(0.365,.39);
\draw[slate!65,thin] (-0.865,0)--(0.315,0);
\draw[berry,line width=.92pt] (-0.275,-0.3526684)
  .. controls (-0.2502554,-0.3526684) and (-0.2255167,-0.3520464) .. (-0.201204,-0.3507221)
  .. controls (-0.1768912,-0.3493979) and (-0.1530086,-0.3473622) .. (-0.1298439,-0.3444567)
  .. controls (-0.1066791,-0.3415512) and (-0.0842283,-0.3377704) .. (-0.0626539,-0.3329973)
  .. controls (-0.0410795,-0.3282242) and (-0.0203776,-0.3224585) .. (-0.0006491,-0.3156634)
  .. controls (0.0190794,-0.3088683) and (0.0378362,-0.3010452) .. (0.0555408,-0.2922259)
  .. controls (0.0732453,-0.2834067) and (0.0898981,-0.2735926) .. (0.1054243,-0.2628644)
  .. controls (0.1209506,-0.2521361) and (0.1353502,-0.2404944) .. (0.1485529,-0.2280532)
  .. controls (0.1617556,-0.2156119) and (0.173761,-0.2023716) .. (0.1845057,-0.1884689)
  .. controls (0.1952505,-0.1745662) and (0.2047343,-0.1600015) .. (0.212904,-0.1449274)
  .. controls (0.2210737,-0.1298534) and (0.2279291,-0.1142703) .. (0.2334301,-0.0983419)
  .. controls (0.2389312,-0.0824135) and (0.2430777,-0.06614) .. (0.245845,-0.0496921)
  .. controls (0.2486122,-0.0332443) and (0.25,-0.0166222) .. (0.25,0)
  .. controls (0.25,0.0166222) and (0.2486122,0.0332443) .. (0.245845,0.0496921)
  .. controls (0.2430777,0.06614) and (0.2389312,0.0824135) .. (0.2334301,0.0983419)
  .. controls (0.2279291,0.1142703) and (0.2210737,0.1298534) .. (0.212904,0.1449274)
  .. controls (0.2047343,0.1600015) and (0.1952505,0.1745662) .. (0.1845057,0.1884689)
  .. controls (0.173761,0.2023716) and (0.1617556,0.2156119) .. (0.1485529,0.2280532)
  .. controls (0.1353502,0.2404944) and (0.1209506,0.2521361) .. (0.1054243,0.2628644)
  .. controls (0.0898981,0.2735926) and (0.0732453,0.2834067) .. (0.0555408,0.2922259)
  .. controls (0.0378362,0.3010452) and (0.0190794,0.3088683) .. (-0.0006491,0.3156634)
  .. controls (-0.0203776,0.3224585) and (-0.0410795,0.3282242) .. (-0.0626539,0.3329973)
  .. controls (-0.0842283,0.3377704) and (-0.1066791,0.3415512) .. (-0.1298439,0.3444567)
  .. controls (-0.1530086,0.3473622) and (-0.1768912,0.3493979) .. (-0.201204,0.3507221)
  .. controls (-0.2255167,0.3520464) and (-0.2502554,0.3526684) .. (-0.275,0.3526684);
\draw[berry,line width=.92pt] (-0.275,0.3526684)
  .. controls (-0.2997446,0.3526684) and (-0.3244833,0.3520464) .. (-0.348796,0.3507221)
  .. controls (-0.3731088,0.3493979) and (-0.3969914,0.3473622) .. (-0.4201561,0.3444567)
  .. controls (-0.4433209,0.3415512) and (-0.4657717,0.3377704) .. (-0.4873461,0.3329973)
  .. controls (-0.5089205,0.3282242) and (-0.5296224,0.3224585) .. (-0.5493509,0.3156634)
  .. controls (-0.5690794,0.3088683) and (-0.5878362,0.3010452) .. (-0.6055408,0.2922259)
  .. controls (-0.6232453,0.2834067) and (-0.6398981,0.2735926) .. (-0.6554243,0.2628644)
  .. controls (-0.6709506,0.2521361) and (-0.6853502,0.2404944) .. (-0.6985529,0.2280532)
  .. controls (-0.7117556,0.2156119) and (-0.723761,0.2023716) .. (-0.7345057,0.1884689)
  .. controls (-0.7452505,0.1745662) and (-0.7547343,0.1600015) .. (-0.762904,0.1449274)
  .. controls (-0.7710737,0.1298534) and (-0.7779291,0.1142703) .. (-0.7834301,0.0983419)
  .. controls (-0.7889312,0.0824135) and (-0.7930777,0.06614) .. (-0.795845,0.0496921)
  .. controls (-0.7986122,0.0332443) and (-0.8,0.0166222) .. (-0.8,0)
  .. controls (-0.8,-0.0166222) and (-0.7986122,-0.0332443) .. (-0.795845,-0.0496921)
  .. controls (-0.7930777,-0.06614) and (-0.7889312,-0.0824135) .. (-0.7834301,-0.0983419)
  .. controls (-0.7779291,-0.1142703) and (-0.7710737,-0.1298534) .. (-0.762904,-0.1449274)
  .. controls (-0.7547343,-0.1600015) and (-0.7452505,-0.1745662) .. (-0.7345057,-0.1884689)
  .. controls (-0.723761,-0.2023716) and (-0.7117556,-0.2156119) .. (-0.6985529,-0.2280532)
  .. controls (-0.6853502,-0.2404944) and (-0.6709506,-0.2521361) .. (-0.6554243,-0.2628644)
  .. controls (-0.6398981,-0.2735926) and (-0.6232453,-0.2834067) .. (-0.6055408,-0.2922259)
  .. controls (-0.5878362,-0.3010452) and (-0.5690794,-0.3088683) .. (-0.5493509,-0.3156634)
  .. controls (-0.5296224,-0.3224585) and (-0.5089205,-0.3282242) .. (-0.4873461,-0.3329973)
  .. controls (-0.4657717,-0.3377704) and (-0.4433209,-0.3415512) .. (-0.4201561,-0.3444567)
  .. controls (-0.3969914,-0.3473622) and (-0.3731088,-0.3493979) .. (-0.348796,-0.3507221)
  .. controls (-0.3244833,-0.3520464) and (-0.2997446,-0.3526684) .. (-0.275,-0.3526684);
\fill[berry] (0.1662481,-0.2101275) circle(.68pt);
\fill[berry] (-0.7162481,0.2101275) circle(.68pt);
\fill[ink] (0,0) circle(.39pt);
\fill[ink] (-0.55,0) circle(.39pt);
\node[ink,inner sep=.5pt] at (-0.55,-0.095) {$Q$};
\node[ink,inner sep=.5pt] at (0,0.095) {$O$};
\end{tikzpicture}
\panel{(c) $k>c^2$}
\end{minipage}
\caption{The foci of $\EE_\lambda$ (purple dots) at $\arg\lambda=112^\circ$
and their loci. From left to right, $(s,q)$ equals $(0.055,-0.62)$,
$(0.0961,-0.62)$ and $(0.20,-0.55)$.}
\label{fig:cassini}
\end{figure}
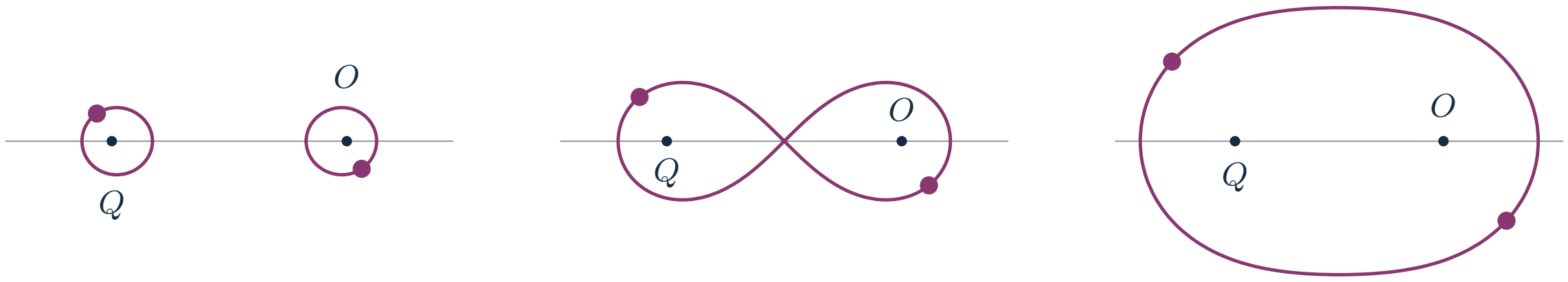

\paperbreak
For $k>0$ and $q\ne0$, put $c=|q|/2$. As $\lambda$ makes one turn,
the circle traced by $d^2$ winds around zero once if $k>c^2$
and does not enclose zero if $k<c^2$. Since the change in $\arg d$
is half that in $\arg(d^2)$, the two foci exchange places in the first
case and return separately in the second. This gives one loop and
two loops, respectively. At $k=c^2$ the foci meet at $M'$, giving
Bernoulli's lemniscate (Figure~\ref{fig:cassini}). If $q=0$, the locus
is a circle of radius $\sqrt k$.

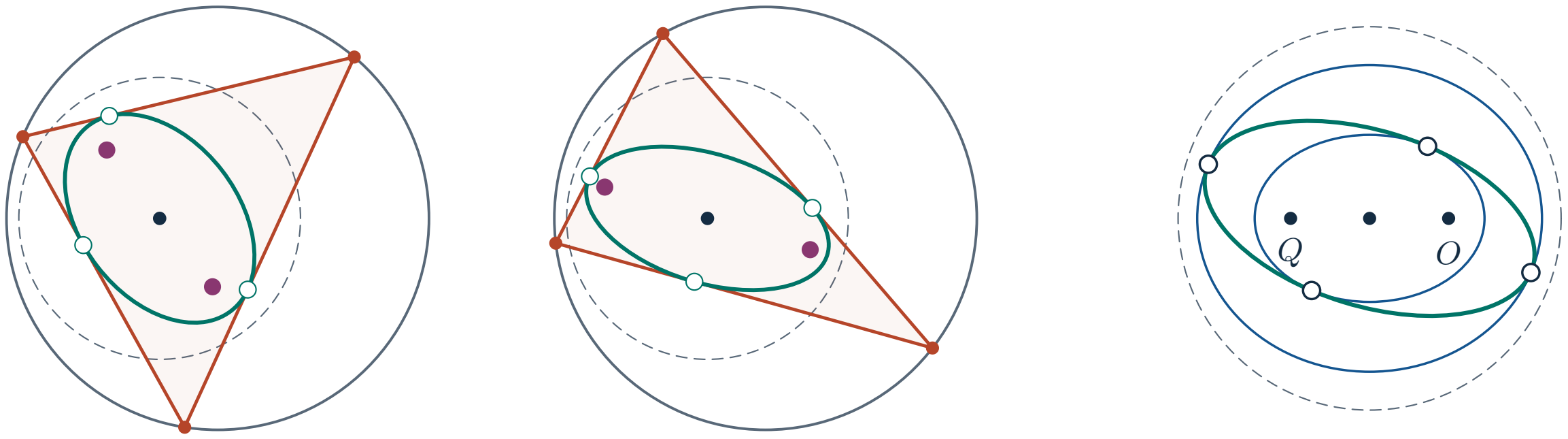
\begin{figure}[!ht]
\centering
\begin{minipage}[b]{.321\linewidth}\centering
\begin{tikzpicture}[geom,scale=2.055]
\path[use as bounding box](-1.09,-1.08) rectangle(1.09,1.08);
\draw[circ] (0,0) circle(1);
\draw[slate,densely dashed,thin] (-0.275,0) circle(0.6666146);
\draw[conic,line width=.9pt,fill=conic,fill opacity=.048] (0.6463342,0.7630545)--(-0.1564598,-0.9876843)--(-0.9223174,0.3864333)--cycle;
\draw[jade,line width=1.1pt,rotate around={-52.2644106:(-0.275,0)}] (-0.275,0) ellipse (0.5529573 and 0.372308);
\fill[berry] (-0.0247836,-0.3233269) circle(1.15pt);
\fill[berry] (-0.5252164,0.3233269) circle(1.15pt);
\fill[conic] (0.6463342,0.7630545) circle(.88pt);
\fill[conic] (-0.1564598,-0.9876843) circle(.88pt);
\fill[conic] (-0.9223174,0.3864333) circle(.88pt);
\filldraw[jade,fill=white] (0.1420501,-0.3366918) circle(1.12pt);
\filldraw[jade,fill=white] (-0.6364647,-0.1264495) circle(1.12pt);
\filldraw[jade,fill=white] (-0.5134675,0.484595) circle(1.12pt);
\fill[ink] (-0.275,0) circle(.9pt);
\end{tikzpicture}
\panel{(a) $\arg\lambda=54^\circ$}
\end{minipage}
\hfill
\begin{minipage}[b]{.321\linewidth}\centering
\begin{tikzpicture}[geom,scale=2.055]
\path[use as bounding box](-1.09,-1.08) rectangle(1.09,1.08);
\draw[circ] (0,0) circle(1);
\draw[slate,densely dashed,thin] (-0.275,0) circle(0.6666146);
\draw[conic,line width=.9pt,fill=conic,fill opacity=.048] (-0.4859415,0.8739913)--(0.7901213,-0.6129505)--(-0.9931115,-0.1171729)--cycle;
\draw[jade,line width=1.1pt,rotate around={-16.9216366:(-0.275,0)}] (-0.275,0) ellipse (0.5927485 and 0.3049988);
\fill[berry] (0.2112526,-0.1479354) circle(1.15pt);
\fill[berry] (-0.7612526,0.1479354) circle(1.15pt);
\fill[conic] (-0.4859415,0.8739913) circle(.88pt);
\fill[conic] (0.7901213,-0.6129505) circle(.88pt);
\fill[conic] (-0.9931115,-0.1171729) circle(.88pt);
\filldraw[jade,fill=white] (0.2216307,0.0494875) circle(1.12pt);
\filldraw[jade,fill=white] (-0.3370683,-0.2995672) circle(1.12pt);
\filldraw[jade,fill=white] (-0.8315159,0.198634) circle(1.12pt);
\fill[ink] (-0.275,0) circle(.9pt);
\end{tikzpicture}
\panel{(b) $\arg\lambda=134^\circ$}
\end{minipage}
\hfill
\begin{minipage}[b]{.321\linewidth}\centering
\begin{tikzpicture}[geom,scale=2.055]
\path[use as bounding box](-1.09,-1.08) rectangle(1.09,1.08);
\begin{scope}[xshift=0.64cm,scale=1.36]
\draw[slate,densely dashed,thin] (-0.275,0) circle(0.6666146);
\draw[orbit,line width=.65pt,rotate around={0:(-0.275,0)}] (-0.275,0) ellipse (0.4 and 0.2904738);
\draw[orbit,line width=.65pt,rotate around={0:(-0.275,0)}] (-0.275,0) ellipse (0.6 and 0.5332682);
\draw[jade,line width=1.15pt,rotate around={-16.9216366:(-0.275,0)}] (-0.275,0) ellipse (0.5927485 and 0.3049988);
\filldraw[ink,fill=white,line width=.65pt] (-0.476856,-0.2507746) circle(.85pt);
\filldraw[ink,fill=white,line width=.65pt] (-0.073144,0.2507746) circle(.85pt);
\filldraw[ink,fill=white,line width=.65pt] (0.2863784,-0.1882333) circle(.85pt);
\filldraw[ink,fill=white,line width=.65pt] (-0.8363784,0.1882333) circle(.85pt);
\fill[ink] (-0.275,0) circle(.65pt);
\fill[ink] (-0.55,0) circle(.65pt);
\fill[ink] (0,0) circle(.65pt);
\node[ink,inner sep=.5pt] at (-0.55,-0.12) {$Q$};
\node[ink,inner sep=.5pt] at (0,-0.12) {$O$};
\end{scope}
\end{tikzpicture}
\panel{(c) Double contacts in (b)}
\end{minipage}
\caption{The ellipse $\EE_\lambda$ (green) and its director circle (dashed)
for $(s,q)=(0.20,-0.55)$. Open dots mark contacts with the triangle
in (a) and (b) and with the fixed confocals in (c).}
\label{fig:contacts}
\end{figure}

\noindent\emph{The two fixed confocals.}
For $0<k<1-|q|$ let $\Sigma_\pm$ be the ellipses with foci
$O,Q$ and full major axes $1\pm k$. We verify that $\EE_\lambda$
touches each $\Sigma_\pm$ at two opposite points
(Figure~\ref{fig:contacts}).

For a unit normal $n=e^{i\theta}$, let $h(\theta)$ be the distance
from $M'$ to the supporting line of $\EE_\lambda$ with that normal.
For $d\ne0$ put $\psi=\arg d$. Projection on the principal axes gives
\[
 h^2=\alpha^2\cos^2(\theta-\psi)+\beta^2\sin^2(\theta-\psi)
 =\tfrac12\bigl(r_D^2+\re(d^2e^{-2i\theta})\bigr).
\]
Here $\alpha^2-\beta^2=|d|^2$, and the last formula still holds
when $d=0$. For $\Sigma_\pm$ replace
$d^2$ by $q^2/4$ and $r_D^2$ by $r_D^2\pm k$. Writing
$s\lambda=ke^{2i\omega}$ gives
\[
 h^2-h_-^2=k\sin^2(\theta-\omega),\qquad
 h_+^2-h^2=k\cos^2(\theta-\omega).
\]
Thus the three ellipses are nested. Equality occurs for one opposite
pair of normals in each comparison. A common supporting line of two
nested ellipses touches both at the same point. The two pairs of
contact normals are perpendicular.

\paperbreak
\noindent\emph{Fixed and moving conics.}
Can a single central conic be tangent to every product triangle,
even if we allow a center other than $M'$? Let $u,v$ be its focal
sum and product. Applying \eqref{eq:param} to the product triangle gives
\[
 q+\overline s\lambda=u+\overline v\lambda^2 .
\]
The two polynomials agree for infinitely many parameters. Comparing
coefficients gives $s=0$, $u=q$ and $v=0$. Conversely, when the
original ellipse is concentric with $\T$, the foci $0,q$ give the
same ellipse for every product triangle. In this case the product map
is the rotation of Proposition~\ref{prop:rotate} followed by reflection
in the real axis.

There is also a geometric explanation of the common director circle.
By Aiyar's orthogonality relation \cite[Lemma~III]{Aiyar}, using the
signed squared radius $(|OH'|^2-1)/2$ of the polar circle, we have
\[
 r_D^2=|M'H'|^2+\tfrac12(1-|OH'|^2)
      =\tfrac12+\tfrac12|QH'|^2-\tfrac14|OQ|^2 .
\]
The second equality uses the midpoint $M'$ of $OQ$.
Proposition~\ref{prop:product-reflection} gives $|QH'|=|s|$.

\subsection{Lengths, angles and power circles}
Return to $ABC$ with arbitrary $R$. Put $h=|OH|^2/R^2$ and
$\theta_A=\arg(A-O)$, cyclically. The circle centered at $M_A$ with
radius $m_A$ is a \emph{power circle} of $ABC$. In metric formulas
we sometimes write $AH$ for the distance $|AH|$.

\begin{proposition}\label{prop:table}
Each quantity in Table~\ref{tab:geom} is constant on $\PP$ precisely
when $O$ is the center or a focus of $\D$.
\end{proposition}

\begin{table}[htbp]
\caption{Metric consequences of the orthocenter criterion.}\label{tab:geom}
\centering
\renewcommand{\arraystretch}{1.12}
\begin{tabular*}{.94\linewidth}{@{\extracolsep{\fill}}ll@{}}
\toprule
Quantity & Value\\ \midrule
$\sum_{\cyc}\sin^2 A$ & $(9-h)/4$\\
$\cos A\cos B\cos C$ & $(1-h)/8$\\
$\sum_{\cyc}\cos(\theta_B-\theta_C)$ & $(h-3)/2$\\
$\sum_{\cyc} m_A^2$ & $3R^2(9-h)/4$\\
Sum of the three power-circle areas & $3\pi R^2(9-h)/4$\\
$\sum_{\cyc} |AH|^2$ & $R^2(3+h)$\\
$|AH|\cdot |BH|\cdot |CH|$ & $R^3|1-h|$\\
\bottomrule
\end{tabular*}
\end{table}
\begin{proof}
The sine rule and $S=R^2(9-h)$ give the first row. The identity
$\sum_{\cyc}\cos^2 A+2\cos A\cos B\cos C=1$ gives
\begin{equation}\label{eq:cos}
 8\cos A\cos B\cos C=1-h .
\end{equation}
Expansion of $|\sum_{\cyc}e^{i\theta_A}|^2=h$ gives the third row.
The median formula gives $\sum_{\cyc}m_A^2=3S/4$. Multiplication by
$\pi$ gives the area sum, recovering the corresponding result of
\cite{DM}, with the nested concentric case studied in \cite{Celik}.
Finally $|AH|=2R|\cos A|$ and its cyclic analogues give the last two
rows. Each entry has finite level sets in $h$, so
Proposition~\ref{prop:criterion} applies.
\end{proof}

Suppose $I_1$ is constant and $F$ is a focus distinct from $O$.
Comparing the last row of Table~\ref{tab:geom} with \eqref{eq:focal-test} gives
\[
 |AF|\,|BF|\,|CF|=|AH|\,|BH|\,|CH|.
\]
For a concentric ellipse this holds for both fixed foci as $H$ moves.
In the focal case $F=H$.

\paperbreak

\subsection{Distances to the vertices and midpoints}
With $O$ as vector origin, $A+B+C=H$. Thus for $P_u=uH$, $u\in\RR$,
$\sum_{\cyc} |AP_u|^2=R^2(3+u(3u-2)h)$. Only $u=0,2/3$ eliminate $h$.
In unit coordinates $M=s/2$ and $M_A=(H-z_1)/2$, giving
\begin{align*}
 \sum_{\cyc} |MA|^2&=3-\frac14|s|^2-\re(\overline{sq}\lambda),\\
 \sum_{\cyc} |MM_A|^2&=\frac14\big(3+|q|^2-2\re(\overline{sq}\lambda)\big).
\end{align*}
Either sum is constant exactly when $sq=0$. In the focal case
$M=H/2=N$, so each $|MM_A|$ equals $R/2$ in ordinary units.

\subsection{The orthic triangle and the focal conic}
Omit the at most two right triangles. In unit coordinates the foot
$H_A$ of the altitude and the orthic centroid $G_H$ satisfy
\begin{equation}\label{eq:feet}
 H_A=\tfrac12(H-\lambda\overline{z_1}^{\,2}),\qquad
 G_H=\tfrac56 H-\tfrac16\lambda\overline H^{\,2}.
\end{equation}
Indeed the reflection of $z_1$ in $BC$ is $z_2+z_3-z_2z_3\overline{z_1}$.
Taking the midpoint gives $H_A$. Averaging and using
$\overline{\sigma_2}=\overline H^{\,2}-2H/\lambda$ gives $G_H$.
The first identity also yields $|H_A-H/2|=1/2$.

\begin{proposition}\label{prop:orthic}
For every nonright triangle,
\begin{equation}\label{eq:orthic}
 \frac{[H_AH_BH_C]}{[ABC]}=\frac{|1-h|}{4},\qquad
 |AH|\cdot|HH_A|=\frac{R^2}{2}|1-h|.
\end{equation}
For an acute triangle the inradius of the orthic triangle is
$r_H=R(1-h)/4$. Thus each quantity satisfies the orthocenter criterion
on its domain.
\end{proposition}
\begin{proof}
The circle with diameter $BC$ contains $H_B,H_C$, and the chord
$H_BH_C$ has length $|BC|\cdot|\cos A|$ by the inscribed angle theorem.
Use the three such lengths and the orthic circumradius $R/2$ in the
area formula to obtain $2|\cos A\cos B\cos C|$. This proves the
first identity by \eqref{eq:cos}. The reflection $H'$ of $H$ in $BC$
lies on $\C$ and $|HH'|=2|HH_A|$. Taking the absolute power of $H$
with respect to $\C$ gives the second identity.

In the acute case the orthic angles are $\pi-2A,\pi-2B,\pi-2C$.
Their cosine sum is $2\sum_{\cyc}\sin^2 A-3=(3-h)/2$.
The formula $\sum\cos A=1+r/R$ applied to the orthic triangle gives
$r_H=R(1-h)/4$.
\end{proof}

For the nested concentric and focal ellipses, respectively, write
$\alpha,\beta$ for the major and minor semiaxes. Formula \eqref{eq:axis}
then gives
\begin{equation}\label{eq:inradius}
 r_H=\frac{\alpha\beta}{\alpha+\beta}
 \quad\text{and}\quad
 r_H=\frac{\beta^2}{2\alpha}.
\end{equation}
Indeed, in the first case $\alpha+\beta=R$ and
$\alpha\beta=R^2(1-h)/4$. In the second, $2\alpha=R$ and
$\beta^2=R^2(1-h)/4$.

The altitudes of an acute triangle bisect the orthic angles. Thus the
orthic incenter is $H$. In a nested focal family the orthic incircle
and circumcircle are fixed. In a nontrivial nested concentric family
their radii are constant while their centers rotate about $O$.

\paperbreak

\subsection{Recovering the focal conic}
By \eqref{eq:orth}, $H=a_2$ precisely when $a_1=0$, since
$|a_2|\ne1$. For any nonright triangle, \eqref{eq:axis}--\eqref{eq:param}
give the unique conic with foci $O,H$ satisfying the three dual
tangency equations. Its eccentricity is $|OH|/R$ and its equation is
\[
 |PO|+|PH|=R\quad(h<1),\qquad ||PO|-|PH||=R\quad(h>1).
\]
In the hyperbolic case a sideline through $N$ is an asymptote.

\subsection{The tangential triangle}
Let the tangents at $B,C$ meet at $T_A$, with $T_B,T_C$ defined
cyclically. Write $\mathcal T$ for their circumcircle.

\begin{proposition}\label{prop:tang}
For every nonright triangle, the center $J$ and radius $r_{\mathcal T}$
of the tangential circle satisfy
\begin{equation}\label{eq:tang}
 \vct{OJ}=\frac{2}{h-1}\vct{OH},\qquad
 r_{\mathcal T}=\frac{2R}{|h-1|},\qquad
 \frac{[T_AT_BT_C]}{[ABC]}=\frac4{|h-1|}.
\end{equation}
Consequently
\begin{equation}\label{eq:geometricmean}
 [H_AH_BH_C]\,[T_AT_BT_C]=[ABC]^2 .
\end{equation}
The area enclosed by $\mathcal T$ is invariant precisely when $sq=0$, and
$\mathcal T$ is fixed as a circle precisely when $q=0$.
\end{proposition}
\begin{proof}
Inversion in $\C$ sends $M_A$ to $T_A$, since $|OM_A|\cdot |OT_A|=R^2$
on a common ray. Thus $\mathcal T$ is the inverse of $\N$, a relation
already used by Weill \cite[Part~II, proof of Theorem~V, p.~287]{Weill1878}
for three consecutive vertices of a contact polygon.
The inverse of the circle of center $N$ and radius $R/2$ has center
vector $R^2\,\vct{ON}/(|ON|^2-R^2/4)$ and radius
$R^3/(2||ON|^2-R^2/4|)$. As $N$ is the midpoint of $OH$, these are the first two formulas in \eqref{eq:tang}.

The inversion distance formula gives
\[
 \frac{|T_BT_C|}{|BC|}=\frac{R^2}{2\,|OM_B|\cdot |OM_C|}.
\]
Now $|OM_A|=R|\cos A|$ and
$\prod_{\cyc} |OM_A|=R^3|1-h|/8$. Multiplying the side ratios and
then dividing by $r_{\mathcal T}/R$ gives the area ratio in
\eqref{eq:tang}. Equation \eqref{eq:orthic} gives
\eqref{eq:geometricmean}. The area assertion follows from
Proposition~\ref{prop:criterion}. Since inversion is fixed,
$\mathcal T$ is fixed exactly when $\N$ is fixed, equivalently when
$H$ is fixed.
\end{proof}

\begin{corollary}\label{cor:products}
Let $P_A$ divide $AT_A$ internally in the ratio $1:2$, and define
$P_B,P_C$ cyclically. Then
\begin{equation}\label{eq:products}
 \prod_{\cyc}|OT_A|=\frac{8R^3}{|1-h|},\qquad
 \prod_{\cyc}|OP_A|=\frac{8R^3 h^{3/2}}{27|1-h|}.
\end{equation}
Both products satisfy the orthocenter criterion.
\end{corollary}
\begin{proof}
The first formula follows by inversion. In unit coordinates
\[
 T_A=\frac{2z_2z_3}{z_2+z_3},\qquad
 P_A=\frac{2z_1+T_A}{3}=\frac{2e_2}{3(z_2+z_3)} .
\]
Hence $|OP_A|/|OT_A|=|e_2|/3=\sqrt h/3$. Multiplication proves the
second identity. The level sets of $h^{3/2}/|1-h|$ are finite, as is
seen by squaring and clearing denominators.
\end{proof}
For $h=5$ these products are $2R^3$ and $10\sqrt5\,R^3/27$.

\paperbreak

\subsection{The polar and de Longchamps circles}
Suppose $ABC$ is obtuse, so $h>1$. The polar circle $\mathcal K$
is centered at $H$ with squared radius $r_{\mathcal K}^2=|AH|\cdot |HH_A|$.
The de Longchamps circle is the circle orthogonal to the three power
circles. Its center $L$ is the reflection of $H$ in $O$.

\begin{proposition}\label{prop:polar}
For an obtuse triangle these radii are related by
\begin{equation}\label{eq:polar}
 r_{\mathcal K}^2=\tfrac12 R^2(h-1),\qquad
 r_L^2=2R^2(h-1)=4r_{\mathcal K}^2.
\end{equation}
On an infinite family of obtuse members, either radius is invariant
exactly when $sq=0$. Either circle is fixed exactly when $q=0$.
\end{proposition}
\begin{proof}
The first identity is \eqref{eq:orthic}. With $O$ as vector origin,
$M_A=(H-A)/2$, so
\[
 |LM_A|^2-m_A^2
 =\tfrac14\big(|A-3H|^2-|3A-H|^2\big)
 =2R^2(h-1).
\]
This positive common power gives the circle orthogonal to the three
power circles. The last two assertions follow from \eqref{eq:orth}.
\end{proof}

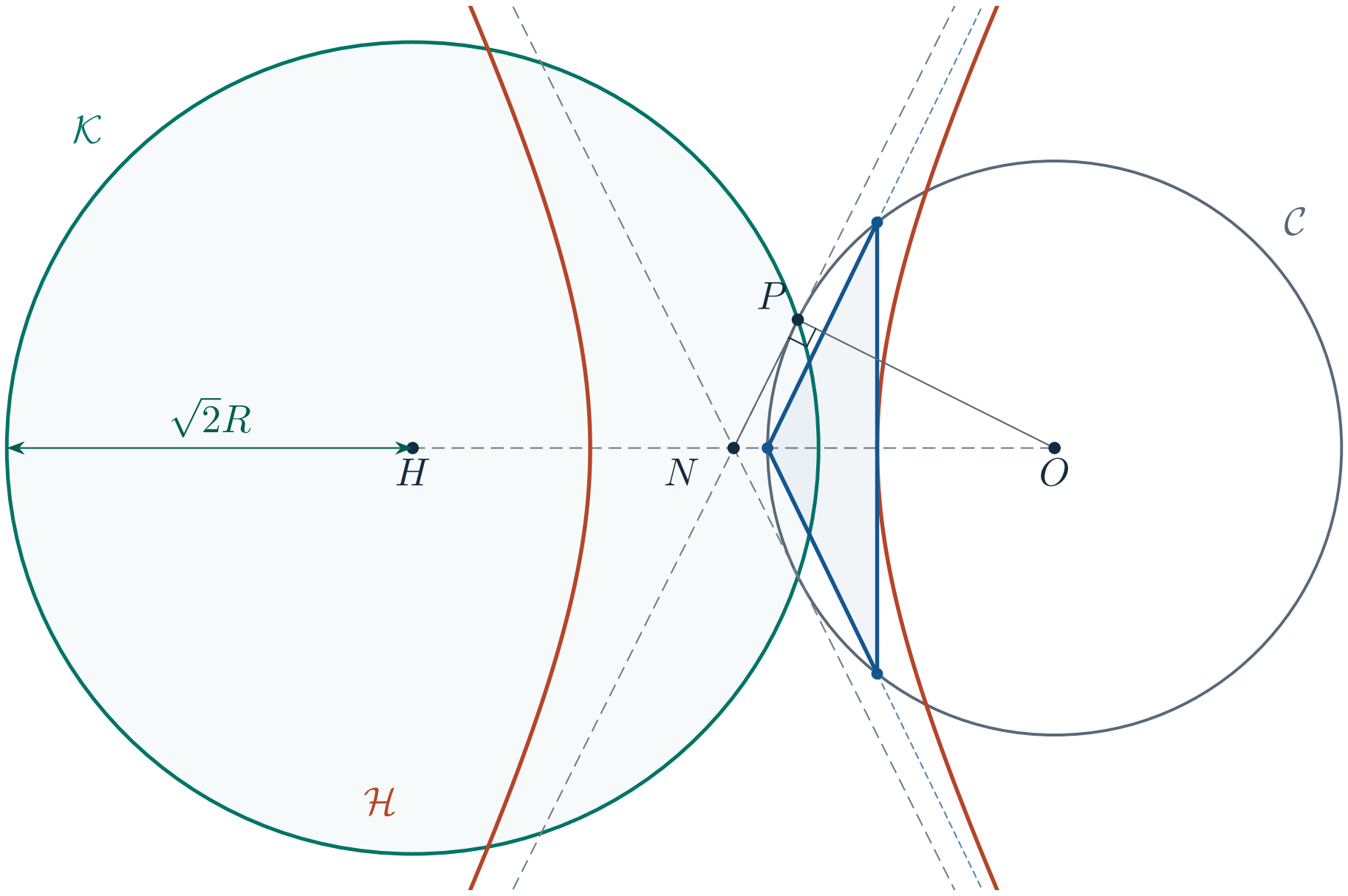
\begin{figure}[htbp]
\centering
\begin{tikzpicture}[geom,scale=2.57,font=\small]
\coordinate(O)at(0,0);\coordinate(H)at(-2.236068,0);
\coordinate(N)at(-1.118034,0);\coordinate(P)at(-.894427,.447214);
\coordinate(A)at(-1,0);\coordinate(B)at(-.618034,-.786151);
\coordinate(C)at(-.618034,.786151);
\draw[jade,line width=.93pt,fill=jade,fill opacity=.035](H)circle(1.414214);
\draw[circ](O)circle(1);
\draw[aux](-2.236068,0)--(0,0);
\begin{scope}
\clip(-3.8,-1.54)rectangle(1.15,1.54);
\foreach \i in {-1,1}{
\draw[aux](-2.1,{-\i*1.963932})--(-.14,{\i*1.956068});
\draw[caustic,samples=90,domain=-1.35:1.35,variable=\u]
 plot({-1.118034+\i*.5*cosh(\u)},{sinh(\u)});}
\draw[extra] (B)--(-.23,-1.584792) (C)--(-.23,1.584792);
\end{scope}
\draw[tri](A)--(B)--(C)--cycle;
\foreach \j in {A,B,C} \fill[orbit] (\j) circle(.58pt);
\draw[slate,thin](O)--(P)--(N);
\begin{scope}[shift={(P)},rotate=-26.56505]
 \draw[ink,thin](.07,0)--(.07,-.07)--(0,-.07);
\end{scope}
\fill[ink](P)circle(.61pt)node[above left]{$P$};
\fill[ink](N)circle(.61pt)node[below left,xshift=-6pt]{$N$};
\fill[ink](O)circle(.61pt)node[below]{$O$};
\fill[ink](H)circle(.61pt)node[below]{$H$};
\draw[jade!80!black,thin,{Stealth[length=1.6mm]}-{Stealth[length=1.6mm]}]
(-2.236068,0)--(-3.650282,0)node[midway,above]{$\sqrt2 R$};
\node[jade]at(-3.37,1.11){$\mathcal K$};
\node[slate]at(.84,.79){$\C$};
\node[conic]at(-2.35,-1.23){$\HH$};
\end{tikzpicture}
\caption{The exceptional focal hyperbola $\HH$. Its asymptote through
$N$ touches $\C$ at $P$. The polar circle $\mathcal K$ has fixed center
$H$ and radius $\sqrt2R$. The blue triangle is the image of
\eqref{eq:example}.}
\label{fig:polar}
\end{figure}

For the focal hyperbola with foci $O,H$ the conjugate semiaxis is
$\beta=R\sqrt{h-1}/2$. It is also the perpendicular distance of $O$
from either asymptote. Thus $r_{\mathcal K}=\sqrt2\,\beta$.
The condition $I_3=16R^6$ is equivalent to $\beta=R$, so both
asymptotes are tangent to the circumcircle exactly in this case
(Figure~\ref{fig:polar}).

\paperbreak

% ======================================================================
\section{The golden ratio on the Euler line}\label{sec:golden}
When do the two circles in Weill's inversion relation coincide?
By Proposition~\ref{prop:tang} this asks when inversion in $\C$ preserves
the nine-point circle $\N$. The answer singles out the level $L_6=16R^6$
of Corollary~\ref{cor:golden-level}. On this level a half-turn about $N$
maps the orthic triangle to the tangential triangle.

\begin{theorem}\label{th:gold}
For a nonright triangle $ABC$ of circumradius $R$, the following
conditions are equivalent.
\begin{enumerate}
\item[\textup{(i)}] $L_6=16R^6$.
\item[\textup{(ii)}] $L_2=4R^2$, or equivalently $|OH|=\sqrt5\,R$.
\item[\textup{(iii)}] $\cos A\cos B\cos C=-1/2$.
\item[\textup{(iv)}] $[H_AH_BH_C]=[ABC]$.
\item[\textup{(v)}] $[T_AT_BT_C]=[ABC]$.
\item[\textup{(vi)}] $\mathcal T=\N$.
\item[\textup{(vii)}] $\C$ and $\N$ intersect orthogonally.
\item[\textup{(viii)}] $N$ is the common midpoint of $H_AT_A,H_BT_B,H_CT_C$.
\item[\textup{(ix)}] The triangle is obtuse and its polar radius is $\sqrt2\,R$.
\end{enumerate}
Under these conditions the ray $OH$ cuts $\N$ at $X,Y$ with
\begin{equation}\label{eq:gold}
 OX=R/\varphi,\qquad OY=\varphi R,\qquad OX\cdot OY=R^2 .
\end{equation}
\end{theorem}
\begin{proof}
By Lemma~\ref{lem:factor} and \eqref{eq:cos}, the first three conditions
are equivalent to $h=5$. By \eqref{eq:orthic} and \eqref{eq:tang},
either area equality means $|1-h|=4$, hence $h=5$ as $h\ge0$.
By Proposition~\ref{prop:tang}, $\mathcal T$ is the inverse of $\N$.
Invariance of $\N$ under inversion in $\C$ is equivalent to orthogonality,
since their radii are unequal. This gives $ON^2=R^2+(R/2)^2$,
again equivalent to $h=5$.

To see the correspondence of the vertices, take $R=1$ and use the
complex coordinates in \eqref{eq:feet} and Corollary~\ref{cor:products}.
Then
\begin{equation}\label{eq:halfturn}
 \frac{H-H_A}{T_A}=
 \frac{(z_1+z_2)(z_1+z_3)(z_2+z_3)}{4z_1z_2z_3}
 =\frac{e_1e_2-e_3}{4e_3}=\frac{h-1}{4}.
\end{equation}
Thus $H_A+T_A=H=2N$ precisely when $h=5$, and the other two
identities follow cyclically. Equation \eqref{eq:polar} proves the
last equivalence. Finally $ON=\sqrt5 R/2>R/2$ and
$OX,OY=ON\mp R/2$, giving \eqref{eq:gold}.
\end{proof}

In particular, the two lengths $OX,OY$ recover the semiaxes of the
exceptional concentric ellipse. Their difference is $R$ and their
product is $R^2$. Conversely, these two relations determine the
lengths uniquely. Figure~\ref{fig:euler} shows these two lengths
and the half-turn in condition \textup{(viii)}.

\begin{remark}
Equation \eqref{eq:halfturn} gives the homothety between the two
derived triangles for any $h\ne1$. With $O$ as vector origin it reads
$H_A=H+(1-h)T_A/4$, and similarly at the other vertices. For $h=5$
the homothety ratio is $-1$, so the center is $H/2=N$.
\end{remark}

\begin{corollary}
On either exceptional sixth-power family, the original, orthic and
tangential triangles have the same area for each parameter. Their
common area varies with the parameter.
\end{corollary}
\begin{proof}
Apply Theorem~\ref{th:gold} and \eqref{eq:area2}.
\end{proof}

\paperbreak
\begin{figure}[htbp]
\centering
\begin{tikzpicture}[geom,scale=3.72,font=\small]
\coordinate(O)at(0,0);\coordinate(N)at(1.118034,0);
\coordinate(H)at(2.236068,0);\coordinate(X)at(.618034,0);
\coordinate(Y)at(1.618034,0);\coordinate(A)at(1,0);
\coordinate(B)at(.618034,.786151);\coordinate(C)at(.618034,-.786151);
\coordinate(P)at(.894427,.447214);
\draw[circ](O)circle(1);
\draw[tri](A)--(B)--(C)--cycle;
\draw[caustic](N)circle(.5);
\draw[slate,thin](-1.1,0)--(2.36,0);
\draw[aux](O)--(P)--(N);
\begin{scope}[shift={(P)},rotate=26.56505]
 \draw[ink,thin](-.064,0)--(-.064,-.064)--(0,-.064);
\end{scope}
\foreach \j in {A,B,C,O,N,H,X,Y,P} \fill[ink] (\j)circle(.53pt);
\node[above left]at(O){$O$};\node[above right]at(N){$N$};
\node[above]at(H){$H$};\node[below left]at(X){$X$};
\node[below right]at(Y){$Y$};
\node[below right]at(A){$A$};\node[above right]at(B){$B$};
\node[below right]at(C){$C$};\node[above left,xshift=6pt,yshift=9pt]at(P){$P$};
\node[slate]at(-.83,.75){$\C$};
\node[conic,right]at(1.52,.39){$\N=\mathcal T$};
\draw[aux](0,-.03)--(0,-1.08) (.618034,-.81)--(.618034,-1.08)
 (1.618034,-.09)--(1.618034,-1.08);
\draw[jade,{Stealth[length=1.5mm]}-{Stealth[length=1.5mm]},thin]
 (0,-1.055)--(.618034,-1.055)node[midway,below]{$R/\varphi$};
\draw[jade,{Stealth[length=1.5mm]}-{Stealth[length=1.5mm]},thin]
 (.618034,-1.055)--(1.618034,-1.055)node[midway,below]{$R$};
\end{tikzpicture}
\panel{(a) The golden division $OX:XY:OY=\varphi^{-1}:1:\varphi$}
\vspace{4mm}

\begin{tikzpicture}[geom,scale=5.05,font=\small]
\coordinate(A)at(1,0);\coordinate(B)at(.618034,.786151);
\coordinate(C)at(.618034,-.786151);
\coordinate(N)at(1.118034,0);\coordinate(TA)at(1.618034,0);
\coordinate(TB)at(1,-.485868);\coordinate(TC)at(1,.485868);
\coordinate(HA)at(.618034,0);\coordinate(HB)at(1.236068,.485868);
\coordinate(HC)at(1.236068,-.485868);
\draw[caustic](N)circle(.5);
\draw[slate!60,thin] (B)--(TA)--(C);
\draw[orbit!60,thin] (B)--(HC) (C)--(HB) (B)--(C);
\draw[aux](HA)--(TA) (HB)--(TB) (HC)--(TC);
\draw[tri](HA)--(HB)--(HC)--cycle;
\draw[jade,line width=1.1pt,dash pattern=on 4pt off 1.5pt,fill=jade,fill opacity=.065]
 (TA)--(TB)--(TC)--cycle;
\foreach \j in {TA,TB,TC} \fill[jade] (\j)circle(.45pt);
\foreach \j in {HA,HB,HC} \fill[orbit] (\j)circle(.45pt);
\foreach \j in {B,C,N,A} \fill[ink] (\j)circle(.41pt);
\node[left]at(B){$B$};\node[left]at(C){$C$};
\node[left,xshift=-1pt,yshift=4pt]at(A){$A$};\node[right,xshift=1pt,yshift=6pt]at(N){$N$};
\node[jade,right]at(TA){$Y=T_A$};\node[jade,below,yshift=-3pt]at(TB){$T_B$};
\node[jade,above,yshift=3pt]at(TC){$T_C$};
\node[orbit,left]at(HA){$H_A=X$};\node[orbit,above right]at(HB){$H_B$};
\node[orbit,below right]at(HC){$H_C$};
\end{tikzpicture}
\panel{(b) A half-turn about $N$ interchanges the two derived triangles}
\caption{An isosceles example, rotated so that $H$ lies on the positive
real axis. In (a) the radii $OP$ and $NP$ meet at right angles.
In the enlargement (b) the three corresponding pairs of vertices
are antipodal on $\N$. The coincidences $X=H_A$ and $Y=T_A$ use
the symmetry of this example.}
\label{fig:euler}
\end{figure}

\paperbreak

% ======================================================================
\section{Consequences and further questions}\label{sec:questions}

\subsection{Median powers on a fixed circle}
Apollonius's theorem gives $4m_A^2=2S-3x$ and its cyclic analogues.
Summing these identities and then their squares gives
\[
 J_2=\frac34 L_2,\qquad J_4=\frac9{16}L_4.
\]
For the second identity see also \cite{PME}. Thus $J_2$ and $J_4$
are invariant on exactly the same families as $L_2$ and $L_4$,
respectively. This correspondence fails for the sixth powers.

\begin{corollary}\label{cor:median-six}
For a fixed outer circle, $J_6$ is constant on a Poncelet family
precisely in the equilateral case.
\end{corollary}
\begin{proof}
Take $R=1$. Cubing the three formulas of Apollonius and summing gives
\[
 64J_6=-12S^3+54SI_2-27I_3 .
\]
By \eqref{eq:start} and \eqref{eq:third},
\[
 256J_6=33S^3-27(S+12)U .
\]
If $J_6$ is invariant, this Laurent polynomial takes the same positive
value infinitely often and is therefore constant. If $S$ varies, then by
\eqref{eq:orth}
\[
 \lambda(S+12)=-\overline{sq}\lambda^2+
 (21-|s|^2-|q|^2)\lambda-sq .
\]
Since $sq\ne0$, this quadratic has a nonzero root. There $U$ is
finite and $S=-12$, giving $33(-12)^3<0$, a contradiction.
Thus $S$ is fixed, so $S+12>0$ forces $U$ to be constant.
Theorem~\ref{th:area} now applies. The converse is immediate.
\end{proof}
Outside the equilateral family, can $J_p$ be invariant for any
$p>0$ other than $2$ and $4$?

The identities for $J_2$ and $J_4$ also apply to triangles inscribed
in an arbitrary ellipse. In this setting simultaneous invariance of
$L_2$ and $L_4$ characterizes the homothetic pair of ratio $1/2$.
The author treats this extension of Proposition~\ref{prop:joint}
and related polygonal questions in \cite{MuradOddPoncelet}.

\subsection{Squared chords at a fixed step}\label{sec:step-chords}
Let $A_1,\ldots,A_n$ be successive vertices on $\C(O,R)$ with
centroid $G$, indexed modulo $n$. Summing over all steps counts
each unordered pair twice, so \eqref{eq:chord} with $m=1$ gives
\[
 C_k:=\sum_{j=1}^n |A_jA_{j+k}|^2,\qquad
 \sum_{k=1}^{n-1}C_k=2n^2\bigl(R^2-|OG|^2\bigr).
\]
For $n=3$ this gives $C_1=C_2=L_2=9R^2-|OH|^2$ since $|OH|=3|OG|$.

The contact polygon of a bicentric polygon lies on the incircle
and its sides touch a conic with a focus at the incenter.
Weill \cite[Part~II, Theorems~VII--IX, pp.~288--289]{Weill1878}
proved that each $C_k$ is invariant in this family, with a value
that may depend on $k$.

For $n\ge4$, which Poncelet pairs consisting of a circle and a
central conic have constant $C_1$? Does constancy of $C_1$ force
every $C_k$ to be constant, or at least force $|OG|$ to be constant?
For related invariants of odd polygons between homothetic ellipses
see \cite{Affine}.

\section*{Acknowledgments and declarations}
The author thanks his wife, Saba Fatema, for insightful discussions
and suggestions. The author reports no conflict of interest and no
financial support for this work. No external datasets were used.

\paperbreak
\begingroup\linespread{1.07}\selectfont

\endgroup

\end{document}